\pdfoutput=1

\documentclass[bj,numbers,noshowframe]{imsart}
\usepackage[T1]{fontenc}
\usepackage{amsmath,amssymb,mathtools,graphicx,booktabs}
\usepackage{pgfplots}\pgfplotsset{compat=1.18}

\startlocaldefs
\numberwithin{equation}{section}

\theoremstyle{plain}
\newtheorem{theorem}{Theorem}[section]
\newtheorem{lemma}[theorem]{Lemma}
\newtheorem{proposition}[theorem]{Proposition}
\theoremstyle{definition}

\newcommand{\E}{\mathbb E}
\newcommand{\Pp}{\mathbb P}
\newcommand{\KL}{\operatorname{KL}}
\newcommand{\diam}{\operatorname{diam}}
\newcommand{\norm}[1]{\left\|#1\right\|_\infty}
\newcommand{\dd}{\mathrm d}
\endlocaldefs

\begin{document}

\begin{frontmatter}
\title{From exit pairs to finite data: sharp minimax reconstruction for one-dimensional diffusions}
\runtitle{Sharp reconstruction from exit data}

\begin{aug}
\author[A]{\inits{T.}\fnms{Tony}~\snm{Newton}\ead[label=e1]{tony.newton79@gmail.com}}
\author[B]{\inits{J.A.}\fnms{Juan Antonio}~\snm{Vega Coso}\ead[label=e2]{jantovc@gmail.com}\orcid{0009-0000-4295-9226}}
\address[A]{Newton Astro Labs, United Kingdom\printead[presep={,\ }]{e1}}
\address[B]{IUFFyM, Universidad de Salamanca, Spain\printead[presep={,\ }]{e2}}
\end{aug}

\begin{abstract}
We determine sharp sup-norm reconstruction rates for drift and diffusivity from spatial exit observations of a one-dimensional diffusion. In each of $N$ independent trials the particle starts at an observed uniform position; one records either its exit side under Poisson resetting at one of two fixed rates, or its exit side and reset-free exit time. With two reset-rate splitting profiles, the optimal sup-norm rates are $(\log N/N)^{s/(2s+7)}$ for diffusivity and physical drift, and $(\log N/N)^{s/(2s+5)}$ for normalized drift. Recording the full reset-free exit time improves diffusivity recovery to $(\log N/N)^{s/(2s+5)}$, the optimal order for diffusivity, physical drift, and normalized drift. A localized full-likelihood perturbation proves the matching lower bound. We also establish adaptive estimation and restrictions on honest confidence regions.
\end{abstract}

\begin{keyword}[class=MSC2020]
\kwd{60J60}
\kwd{62G05}
\kwd{62G20}
\kwd{35R30}
\end{keyword}

\begin{keyword}
\kwd{Adaptive estimation}
\kwd{Fisher information}
\kwd{first passage}
\kwd{inverse diffusion}
\kwd{minimax risk}
\kwd{stochastic resetting}
\end{keyword}

\end{frontmatter}

\section{Introduction and main results}
A particle moving between two absorbing boundaries can be observed through its exit side, its exit time, or both; the exit side and time together form the exit pair studied in~\cite{B1}. The exit side describes the spatial bias of the motion. The exit time also measures its speed. We ask how accurately these observations determine a spatially varying diffusivity and drift when only finitely many independent experiments are available.

The generator on $[0,1]$ is
\begin{equation}\label{gen}
\mathcal L u=D u''+b u',\qquad r=D^{-1},\qquad g=b/D.
\end{equation}
Here $D$ is uniformly positive. For an integer $s\ge2$ let $\mathcal P_s$ consist of pairs $(D,b)$ with $D\ge d_*>0$ and $\|D\|_{C^s}+\|b\|_{C^s}\le M$, where $\|u\|_{C^s}=\sum_{k=0}^s\|u^{(k)}\|_\infty$. We take $d_*<1$ and $M>2$ so that the constant pairs $(1,0)$ and $(1,1)$ have neighborhoods in the class. A fixed physical interval of length $\ell>0$ is equivalent by rescaling. Constants below may depend on the class, the fixed rates and the fixed allocation fractions, but not on sample size.

In both experiments, the observed starting position $X$ is uniform on $[0,1]$. Write $J=0$ for a left exit and $J=1$ for a right exit. A reset returns the particle to this same position at the times of an independent Poisson clock, as in stochastic resetting \cite{EvansMajumdar,EMS}; resetting of this kind has been realized experimentally with optical traps \cite{TalFriedman,Besga}. We distinguish two experiments:
\begin{itemize}
\item $E_{\rm side}$: the final exit side $J$ at one of two fixed rates $0<\lambda_1<\lambda_2$. Each rate receives a fixed positive fraction of $N$ independent trials.
\item $E_{\rm joint}$: the final exit side $J\in\{0,1\}$ and physical absorption time $T$ without resetting, in $N$ independent trials.
\end{itemize}
For a coefficient $f$ write $R_N^E(f)=\inf_{\widehat f}\sup_{(D,b)\in\mathcal P_s}\E_{D,b}^{E}\|\widehat f-f\|_\infty$, and put $t_N=\log N/N$ for $N\ge3$. The central question is whether observing the entire duration distribution can improve the reconstruction order obtainable from the splitting and mean-duration profiles.

\begin{theorem}[Main minimax theorem]\label{main}
For the preceding experiments,
\begin{align}
 R_N^{\rm side}(D)&\asymp R_N^{\rm side}(b)\asymp t_N^{s/(2s+7)},&
 R_N^{\rm side}(g)&\asymp t_N^{s/(2s+5)},\label{side_rate}\\
 R_N^{\rm joint}(D)&\asymp R_N^{\rm joint}(b)\asymp R_N^{\rm joint}(g)
 \asymp t_N^{s/(2s+5)}.\label{joint_rate}
\end{align}
There are estimators attaining these orders simultaneously on any prescribed finite range of integer smoothness classes, without knowing the actual smoothness. The joint-data upper bound uses only regression estimates of the conditional means of $J$ and $T$ given $X$; the lower bound uses the full joint likelihood.
\end{theorem}

The exact two-profile inverse in \cite[Theorem 5.2]{B1} is the starting point, not a result claimed here as new. Earlier inverse first-exit work \cite{BalChou} uses first-passage distributions at prescribed starts and spectral reconstruction; with Poisson resetting, \cite{Abundo} recovers the law of the starting point from first-passage data when the coefficients are known. Our experiment observes spatially distributed starts. Nonparametric estimation of the coefficients from observed paths \cite{Hoffmann,Dalalyan,CGR}, low-frequency diffusion inference \cite{GHR,NicklSohl} and minimax estimation of the diffusion coefficient from repeated sample paths \cite{EllaMintsa} treat different observation experiments. Belousov, Hassanali and Rold\'an \cite{BHR} infer local diffusivity from escape probabilities and mean exit times in small spatial windows. Conditional splitting probabilities have also been used to infer hidden states of drift-diffusive processes \cite{Sezik}. Our spatial profiles and full-likelihood bounds concern the global inverse and its statistical rates, within the general framework of statistical inverse problems for differential equations \cite{Nickl}. The regression and testing tools are classical \cite{Stone,Tsybakov}. The main mathematical issues are the cancellation of the leading derivative in the two-rate inverse, and the control of full exit-density information under localized coefficient perturbations. Sections 2--5 prove the rates. Section 6 treats adaptation and confidence regions. Experimental design and parametric identifiability will be treated in separate work.

\section{Two-rate identities and deterministic stability}\label{sec:tworate}
For the reset-free exit pair $(J_0,T_0)$, define $u_{j,i}(x)=\E_x[e^{-\lambda_iT_0};J_0=j]$ and $F_i=u_{0,i}+u_{1,i}$. A reset cycle succeeds with probability $F_i$. The renewal equation gives the eventual left-exit probability $q_i=u_{0,i}/F_i$ (for this probability under Poisson resetting, see \cite{PalPrasad,Villarroel}). The channel equations are $u''+gu'=\lambda_i r u$, with endpoint values $(1,0)$ for $u_{0,i}$ and $(0,1)$ for $u_{1,i}$.

The maximum principle \cite{ProtterWeinberger} yields $F_i\le1$ and a uniform lower bound: $e^{K(x-1)}$ is a subsolution when $d_*K^2-MK-\lambda_i\ge0$. Integration of the equation for $F_i'$ and Rolle's theorem bound $F_i'$ uniformly. Differentiating the equation then bounds $F_i$ in $C^{s+2}$. With $G_0(x)=\int_0^x g$, the Wronskian gives
\begin{equation}\label{wron}
 -q_i'=c_i e^{-G_0}/F_i^2,\qquad
 c_i^{-1}=\int_0^1 e^{-G_0}/F_i^2\,\dd x .
\end{equation}
Thus $-q_i'$ is separated uniformly from zero and $q_i$ is bounded in $C^{s+2}$, including at the endpoints.

Put $L_i=\log(-q_i')$, $h_i=L_i'$, $z=L_1-L_2$ and $\Delta=\lambda_2-\lambda_1$. From \eqref{wron}, $z$ is bounded in $C^{s+2}$ although $L_i$ need only be bounded in $C^{s+1}$. Using $h_i=-g-2F_i'/F_i$ in the channel equation gives
\begin{equation}\label{schw}
 h_i'-\tfrac12 h_i^2=-2\lambda_i r-g'-\tfrac12g^2,
 \qquad 2\Delta r=z''-\tfrac12(h_1^2-h_2^2).
\end{equation}
This is the Schwarzian identity of \cite{B1} in a form suited to stability.

\begin{theorem}\label{det}
For two admissible pairs with profile distance $\delta=\max_i\|q_i-\widetilde q_i\|_\infty$,
\begin{align}
 \norm{D-\widetilde D}+\norm{b-\widetilde b}&\le C\delta^{s/(s+3)},\\
 \norm{g-\widetilde g}&\le C\delta^{s/(s+2)}.
\end{align}
Both exponents are optimal on the stated classes.
\end{theorem}
\begin{proof}
Define $Z(x)=\int_0^x(z-\widetilde z)$. For each $i$, $L_i-\widetilde L_i=a_i(q_i'-\widetilde q_i')$, where $a_i=\int_0^1 [tq_i'+(1-t)\widetilde q_i']^{-1}\dd t$. The slope separation and the $C^2$ bounds give a uniform $C^1$ bound on $a_i$. Integration by parts shows $\norm Z\le C\delta$. Also $\|Z\|_{C^{s+3}}\le C$. Finite-interval derivative interpolation (Taylor approximation on one-sided intervals of width $\delta^{1/k}$ for a bounded $C^k$ function) gives $\norm{Z'''}\le C\delta^{s/(s+3)}$. Applying the same interpolation directly to $q_i-\widetilde q_i$ yields $\norm{h_i-\widetilde h_i}\le C\delta^{s/(s+2)}$. Equation \eqref{schw} proves the bound for $r$ and $D$.

For $g$, define $H=(\lambda_2h_1-\lambda_1h_2)/\Delta$ and $A=(\lambda_2h_1^2-\lambda_1h_2^2)/(2\Delta)$. Then $V=g+H$ satisfies $V'=A-g^2/2$ and $\int_0^1 V=0$, by \eqref{wron} and $F_i(0)=F_i(1)=1$. The difference $V-\widetilde V$ solves a linear equation with coefficient $(g+\widetilde g)/2$ and forcing $A-\widetilde A+(g+\widetilde g)(H-\widetilde H)/2$, bounded by $C\delta^{s/(s+2)}$. Its integral is zero, so it vanishes at a point; the integrating factor bounds it uniformly. This proves the estimate for $g$; $b=Dg$ gives the remaining estimate. Sharpness is proved by the alternatives in Section~\ref{sec:alternatives}.
\end{proof}

We shall also use a linear inverse for $g$. The positive function $W=\exp(\frac12\int_0^x V)$ solves
\begin{equation}\label{driftbvp}
 W''-HW'+\frac{\lambda_1\lambda_2}{4\Delta^2}(h_1-h_2)^2W=0,
 \quad W(0)=W(1)=1,\quad g=2W'/W-H.
\end{equation}
For the operator on the left, division of its action on $Wf$ by $W$ gives $f''+(2W'/W-H)f'$. With zero endpoint data the latter has a uniformly bounded inverse from $L^\infty$ to $W^{1,\infty}$, by integrating the first-order equation for $f'$ and imposing $\int f'=0$. This proves uniqueness and Lipschitz perturbation stability of \eqref{driftbvp} near the exact slopes by the Neumann series. Since $W=\exp(\frac12\int_0^x V)$ and $V=g+H$ is uniformly bounded on the class, $W\ge e^{-\norm{V}/2}$. The inverse bound depends only on a bound for $2W'/W-H$, and the resulting uniform perturbation estimate preserves positivity for sufficiently small perturbations. No sign assumption on the zero-order coefficient in \eqref{driftbvp} is used. Quantitatively, there are constants $\eta_0,C>0$ depending only on the class such that, if $\norm{\widetilde h_i-h_i}\le\eta_0$ for $i=1,2$, the problem \eqref{driftbvp} with $\widetilde h_i$ in place of $h_i$ has a unique solution $\widetilde W$, with $\|\widetilde W-W\|_{W^{1,\infty}}\le C\max_i\norm{\widetilde h_i-h_i}$ and $\widetilde W\ge\tfrac12\min W$.

\subsection{The known-diffusivity case: one spatial profile}
For a known $r$ and one positive rate $\lambda$, the inverse can be written directly in physical coordinates. Write $q=u_0/F$, $h=q''/q'$ and $W=1/F$. Then
\begin{equation}\label{knownD}
 W''-hW'+\lambda r W=0,\quad W(0)=W(1)=1,\qquad g=2W'/W-h.
\end{equation}
Indeed subtracting $q$ times the channel-sum equation from the left-channel equation yields $h+g+2F'/F=0$. Substitution of $F=1/W$ gives \eqref{knownD}. The realizable solution has $W\ge1$; put $p=-1/q'>0$. For a zero-endpoint function $f$, integration by parts and $(pW')'+\lambda rpW=0$ give
\[
 \int_0^1p(|f'|^2-\lambda r|f|^2)\,dx=\int_0^1pW^2|(f/W)'|^2\,dx.
\]
Thus the homogeneous boundary problem has no nonzero solution and the positive realizable solution is unique. The conjugation argument used for \eqref{driftbvp} also gives local Lipschitz stability in the recovered log-slope derivative when $r$ is fixed and the class bounds hold. This is a two-derivative inverse, not a claim that one unknown-diffusivity profile identifies both coefficients. A fixed finite mesh does not by itself identify an arbitrary smooth drift.

\section{Optimal recovery from two exit-side profiles}\label{sec:side}
\subsection{Localized alternatives}\label{sec:alternatives}
Start from $r=g=1$. Let $\psi\in C_c^\infty(0,1)$ be nonzero and let $v_h=ch^s\psi'''((x-a)/h)$ on an interval $I=[a,a+h]\subset[1/4,3/4]$. The constant $c>0$ is small and fixed. The two families are $(r,g)=(1+v_h,1)$ and $(1,1+v_h)$. They lie in $\mathcal P_s$; the first changes both $D$ and $b$ by order $h^s$, the second changes $g$ by that order. The moments $\int_I (x-a)^k v_h(x)\dd x$ vanish for $k=0,1,2$.

For a fixed rate, the channel differences have zero endpoint data and solve the baseline equation $u''+u'-\lambda u$ with forcing $\lambda v_h u$ in the first family and $-v_h u'$ in the second. Its Green kernel $K(x,y)$ is continuous with bounded one-sided derivatives. For $y\in I$, $|K(x,y)|\le C d(x)$, where $d(x)=\min(x,1-x)$; the same holds for any fixed number of $y$ derivatives off the diagonal. These facts follow from the product of the left and right fundamental solutions divided by their nonzero Wronskian. The $x$ derivative is bounded on both sides. Hence the channel differences are $O(h^{s+1})$ in $C^1$. Replacing the perturbed channel in the forcing by the baseline incurs error $O(d(x)h^{2s+2})$.

Write baseline quantities with subscript 0. The exact quotient difference is $(u_0-u_{0,0}-q_0(F-F_0))/F$, where $u_0$ denotes the left channel. In the first family its linear kernel, apart from the factor $\lambda$, is
\[
 K(x,y)[u_{0,0}(y)-q_0(x)F_0(y)].
\]
The bracket vanishes at $y=x$, so the jump of the Green kernel's first derivative in $y$ is multiplied by zero. The first derivative of the product is uniformly Lipschitz. In the second family the corresponding kernel has $u_{0,0}'-q_0(x)F_0'$ in the bracket; it is Lipschitz but need not be differentiable at $y=x$. Taylor expansion and the zero moments give the following bounds for the first and second families, respectively:
\begin{equation}\label{local_side}
 |q-q_0|\le
 \begin{cases}C h^{s+3}&x\in I,\\ C d(x)h^{s+4}&x\notin I\end{cases}
 \quad\text{or}\quad
 |q-q_0|\le
 \begin{cases}C h^{s+2}&x\in I,\\ C d(x)h^{s+4}&x\notin I.\end{cases}
\end{equation}
Outside $I$, use the second-order Taylor expansion of the smooth kernel. The nonlinear error is of the indicated outside order since $2s+2\ge s+4$. These bounds prove sharpness in Theorem~\ref{det}.

By \eqref{wron}, $q_0(1-q_0)\ge c_1 d(x)$. The Bernoulli KL divergence is at most $(q-q_0)^2/[q_0(1-q_0)]$. Integration in $x$ gives one-trial divergence $O(h^{2s+7})$ and $O(h^{2s+5})$ for the two families. Pack $K_h\asymp h^{-1}$ disjoint intervals and use the common baseline. The sup-norm coefficient separations are at least $c_2h^s$. Fano's inequality \cite{Tsybakov} bounds the probability of misclassification from below by $1-(\overline{\KL}+\log2)/\log K_h$, with $\overline{\KL}$ the average $N$-trial divergence to the baseline. Choose $h=c_3t_N^{1/(2s+7)}$ or $c_3t_N^{1/(2s+5)}$, respectively, with $c_3$ small. Nearest-alternative decoding proves the lower bounds of \eqref{side_rate}.

\subsection{A corrected derivative estimator}
The smoother log-slope difference in \eqref{schw} must be estimated before taking its second derivative. We give an explicit estimator, a local polynomial derivative kernel of the kind described in \cite[Chapter~1]{Tsybakov}.

For a bandwidth $d$, choose an interval $[a,a+d]\subset[0,1]$ containing $x$, with $a=\min(\max(x-d/2,0),1-d)$. Put $u=(y-a)/d$, $v=(x-a)/d$, and $p=s+1$. For $j=1,2$ take $K_{x,d,j}(y)=d^{-j-1}P(u)$ on this interval, zero outside, where $P=u^2(1-u)^2 Q(u)$ and $Q$ has degree at most $p$. Determine $Q$ by
\[
 \int_0^1 P(u)u^k\dd u=\left.\frac{\dd^j}{\dd u^j}u^k\right|_{u=v},\qquad 0\le k\le p.
\]
The weighted monomial Gram matrix is positive definite. Its inverse bounds the kernel uniformly in $v$. Thus the kernel reproduces derivatives of polynomials of degree at most $p$, vanishes at both ends, and satisfies $\|K\|_1\le Cd^{-j}$, $\|K\|_2\le Cd^{-j-1/2}$, $\|K'\|_2\le Cd^{-j-3/2}$ and $\|K\|_\infty\le Cd^{-j-1}$, $\|K'\|_\infty\le Cd^{-j-2}$. For bounded $C^{s+2}$ functions its derivative bias is $O(d^{s+2-j})$ by Taylor's theorem.

Split the sample at each rate into two independent parts of proportional size. Let $a_N=t_N^{1/(2s+5)}$. Estimate $-q_i'$ and $q_i''$ by sample means of $-K_{x,a_N,1}(X)Y$ and $K_{x,a_N,2}(X)Y$, with $Y=1-J$. Bernstein's inequality \cite{GineNickl} on polynomial-size grids yields simultaneous errors
\[
 O\big(a_N^{s+2-j}+\sqrt{t_N}a_N^{-j-1/2}+t_Na_N^{-j-1}\big)=O(a_N^{s+2-j}),
\]
with failure probability $O(N^{-2})$ (or any fixed inverse power by adjusting constants). Clip the slope estimates to known positive bounds and interpolate them linearly on a grid of mesh comparable to $a_N^{s+1}$. The resulting pilots $P_i$ obey $\|P_i+q_i'\|_\infty=O(a_N^{s+1})$ and $\|P_i'\|_\infty\le C$ on this event. If this Lipschitz constraint fails, the fallback rule below applies. Estimate $h_i=-q_i''/(-q_i')$ by the pilot ratio, extending the second derivative estimates from a grid of mesh at most $N^{-1}$ and clipping. Then $\|\widehat h_i-h_i\|_\infty=O(a_N^s)$.

With the independent second sample, set $d_N=t_N^{1/(2s+7)}$, $K=K_{x,d_N,2}$, and
\begin{equation}\label{onestep}
 T_i(x)=\int K(y)[\log P_i(y)-1]\dd y+
 \frac1{n_i}\sum_{k=1}^{n_i}(K/P_i)'(X_{ik})Y_{ik}.
\end{equation}
Here $n_i$ is the second-part sample size; the pilot $P_i$ comes from the first part, so conditionally on it the summands are independent. Integration by parts, with no boundary term, shows that the conditional expectation is $\int K[\log P_i+(-q_i')/P_i-1]$. The bracket differs from $L_i$ by $O(a_N^{2s+2})$ by Taylor's theorem; its first-order pilot error cancels. The conditional variance bound is $O(d_N^{-7})$ and the summand envelope is $O(d_N^{-4})$. Apply Bernstein on the fine grid, again with failure probability $O(N^{-2})$. The difference $T_1-T_2$ targets the smoother function $z''$ and has uniform error
\begin{equation}\label{onescale}
 O\big(d_N^s+d_N^{-2}a_N^{2s+2}+\sqrt{t_N}d_N^{-7/2}+t_Nd_N^{-4}\big)=O(d_N^s).
\end{equation}
The second term has a strictly larger exponent of $t_N$ because $(2s+2)/(2s+5)>(s+2)/(2s+7)$. Equation \eqref{schw} now gives the estimator of $r$, clipped to $[1/M,1/d_*]$; invert it to obtain $\widehat D$. Nearest-neighbor interpolation contributes $O(N^{-1})$. For $g$ use \eqref{driftbvp} with the estimated $h_i$. Its inverse stability yields $O(a_N^s)$ error, with the fallback rule below when the perturbed boundary problem is not uniquely solvable or its solution is not bounded below by $w_*$. Finally $\widehat b=\widehat D\widehat g$. All estimators can be clipped to uniform bounds. \emph{Fallback rule.} If one of the conditions used above fails, namely the Lipschitz bound $\|P_i'\|_\infty\le C$, unique solvability of \eqref{driftbvp} with the estimated $h_i$, or the lower bound $\widetilde W\ge w_*$, where $w_*>0$ is half the uniform lower bound of $W$ over the class, the procedure returns the fixed pair $(D,b)=(1,0)$, which lies in $\mathcal P_s$. All three conditions can be checked from the data, and they hold on the intersection of the two concentration events for $N$ larger than a constant depending only on the class, by the quantitative stability of \eqref{driftbvp} in Section~\ref{sec:tworate}; the complement has probability $O(N^{-2})$, and since every estimator is clipped to its uniform sup-norm bounds, the fallback contributes $O(N^{-2})$ to the expected risk. Integrating the high-probability bounds proves the upper half of \eqref{side_rate}. The one-step construction improves the asymptotic diffusivity exponent relative to directly differentiating the less smooth log-slope (respectively $s/(2s+7)$ and $(s-1)/(2s+5)$). It is not asserted to improve practical finite-sample accuracy. Independent simulations at $N=2\times10^5$ and $8\times10^5$ did not show a reliable gain, and the derivative-kernel variance and bandwidth sensitivity are especially substantial near the endpoints.

\section{Joint observations: two derivatives suffice}\label{jointupper}
Without resetting, let $p(x)=\Pp_x(J=1)$ and $m(x)=\E_x T$. These observables satisfy the Dirichlet problems \cite[Chapter~2]{Redner}
\begin{equation}\label{moments}
 p''+gp'=0,\quad p(0)=0,\ p(1)=1;\qquad
 m''+gm'=-r,\quad m(0)=m(1)=0.
\end{equation}
They have unique solutions by integration of the first-order equations for the derivatives. The coefficient inverse is
\begin{equation}\label{momentinverse}
 g=-p''/p',\qquad r=-m''-gm',\qquad D=1/r,\quad b=g/r.
\end{equation}
The integrating factor gives uniform $C^{s+2}$ bounds for $p,m$, a uniform positive lower bound for $p'$, and $r\ge1/M$. Consequently, interpolation gives a deterministic modulus $C\delta^{s/(s+2)}$ for all three coefficients when both profiles are known within $\delta$ in sup norm.

To estimate the derivatives in \eqref{momentinverse}, use the same polynomial kernels of Section~\ref{sec:side}, now with $Y=J$ or $Y=T$, and bandwidth $a_N=t_N^{1/(2s+5)}$. The absorption times have uniformly bounded exponential moments at some positive argument: \eqref{moments} gives $\sup_x m(x)\le C$, so Markov's inequality and the strong Markov property give geometric survival on successive intervals of duration $2C$. Therefore the kernel summands have the Bernstein moment bound with variance proxy $C a_N^{-2j-1}$ and scale $C a_N^{-j-1}$. For example, their $k$th absolute moments, $k\ge2$, are at most $k!C^k\|K\|_2^2\|K\|_\infty^{k-2}$. Union bounds on a fine grid yield first- and second-derivative errors $O(a_N^s)$ with probability $1-O(N^{-2})$. Clip the estimates of $p'$ and $r$ to their known positive bounds before division, clip the outputs to their uniform bounds, and extend to the interval as before. This proves the upper half of \eqref{joint_rate}.

\section{Minimax lower bounds for joint exit data}\label{jointlower}
The upper bound in Section~\ref{jointupper} uses only two conditional means given the starting position. To prove optimality, we bound the statistical distance between the joint laws of the observed starting position, exit side, and exit time. We work with smooth localized alternatives; their higher derivatives need not be bounded uniformly beyond order $s$.

\subsection{Density estimates}
For the diffusivity alternatives below, let $r$ be smooth with $1/2\le r\le2$ and bounded $C^2$ norm, equal to one near both endpoints. Write $f_j(t,x)\,\dd t=\mathbb P_x(T\in\dd t,J=j)$ for the exit-side subdensity for generator $r^{-1}\partial_x^2$. With uniform $X$, these subdensities give the joint observation density with respect to Lebesgue measure in $x,t$ and counting measure on the exit side. Denote the killed backward semigroup by $P_t$. The reference density $f_j^0$ is for $r=1$. Set $w(t)=1+t+t^{-1}$.

\begin{lemma}\label{densitylemma}
Uniformly over these coefficients, for $x\in[1/4,3/4]$ and either exit side,
\begin{equation}\label{derivativeintegral}
 \int_0^\infty w(t)\frac{|f_{j,t}|^2+|f_{j,tx}|^2+|f_{j,tt}|^2}{f_j}(t,x)\dd t\le C.
\end{equation}
For all interior $x$ and $t>0$, $|\log(f_j/f_j^0)|\le Cw(t)$. The same log-ratio estimate holds for $f_j^0(t,\phi(x))$ in place of $f_j$, where $\phi$ is an increasing diffeomorphism fixing the endpoints with derivative bounded above and below by positive constants. For the baseline, \eqref{derivativeintegral} also holds with $|f_{j,x}^0|^2/f_j^0$ in the integrand.
\end{lemma}
\begin{proof}
We give the main steps; the details are in Appendix~\ref{app:density}. Let $1/2\le r\le2$, $\|r\|_{C^2}\le M_2$, and $r=1$ near the endpoints. Write $f_j$ for the exit-side density of $r^{-1}\partial_x^2$. Set $y(x)=\int_0^x\sqrt r\,du$, $L=y(1)$, and $B'=\beta$ in intrinsic coordinates. The transformed generator and gauge potential are
\[
\partial_y^2+\beta\partial_y,\qquad \beta=\frac{r'}{2r^{3/2}},\qquad
Q=\frac{\beta_y}{2}+\frac{\beta^2}{4}=\frac{r''}{4r^2}-\frac{5(r')^2}{16r^3}.
\]
Both $\|B\|_\infty$ (take $B(0)=0$) and $\|Q\|_\infty$ are uniformly bounded. The stopped Brownian change of measure \cite[Section~3.5]{KaratzasShreve} gives the endpoint factor $e^{(B(jL)-B(y))/2}$ and path factor $e^{-\int_0^t Q(Y_u)du}$. Thus $e^{-C(1+t)} f_{j,L}^0\le f_j\le e^{C(1+t)} f_{j,L}^0$. The same comparison holds for killed transition kernels in the intrinsic coordinate; change back to $x$ contributes a bounded Jacobian.

For the left exit put $d=y/L$, $\tau=t/L^2$, $G(z)=ze^{-z^2/(4\tau)}$. Then, by the method of images \cite{BorodinSalminen}, $f^0_{0,L}=L(4\pi t^3)^{-1/2}S$, where $S=\sum_{n\in\mathbb Z}G(d+2n)$. For $0<d\le1/2$ pair opposite images. Since $G'(z)=(1-z^2/(2\tau))e^{-z^2/(4\tau)}$, the mean value theorem gives
\[
\frac{|S-G(d)|}{G(d)}\le 2\sum_{n\ge1}\left(1+\frac{(2n+1/2)^2}{2\tau}\right)e^{-n(2n-1)/(2\tau)}.
\]
For $\tau\le1/64$, monotonicity in $1/\tau$, $e>2$ and $n^2\le4^{n-1}$ bound this by $402\,2^{-32}/(1-4\,2^{-32})<9.36\cdot10^{-8}$.
For $1/2<d<1$, put $P_n=G(d+2n)-G(2n+2-d)>0$; $S=\sum_{n\ge0}P_n$. Integrating $-G'$ from $d$ to $2-d$ after translation by $2n$ yields
\[
\frac{P_n}{P_0}\le2(1+4n)^2e^{-n(n+1/2)/\tau},\qquad
\sum_{n\ge1}P_n/P_0\le\frac{50\,2^{-96}}{1-4\,2^{-96}}<6.32\cdot10^{-28}.
\]
Indeed $z\ge1/2$ implies $z^2/(2\tau)-1\ge z^2/(4\tau)$; the exponential ratio is $e^{-(nz+n^2)/\tau}$. For $P_0$, substitute $z=d+u$, $0\le u\le2(1-d)$. Since $1\le z+d\le2$, the ratio of exponential factors lies between $e^{-u/(2\tau)}$ and $e^{-u/(4\tau)}$. The derivative prefactor is comparable to $d/\tau$. Integration gives $P_0\asymp G(d)\min(1,(1-d)/\tau)$. Reflection handles the right exit. Thus, with $D_j=|y-jL|$, uniformly for small $t$,
\begin{equation}\label{smallt}
f^0_{j,L}(t,y)\asymp t^{-3/2}D_j e^{-D_j^2/(4t)}\min\{1,(L-D_j)/t\}.
\end{equation}
All constants are uniform for $L\in[1/\sqrt2,\sqrt2]$.

For the localized family used below, $v_h=ch^s\psi'''((x-a)/h)$, $\psi\in C_c^\infty(0,1)$ and $s\ge2$, $\|\partial_x^kv_h\|_\infty\le ch^{s-k}\|\psi^{(3+k)}\|_\infty$ for $k\le2$. Thus the required $C^2$ bound is uniform, not necessarily small at $s=2$. On any fixed compact interior strip choose $\rho=\epsilon t$ at small times and rescale $F(\sigma,\xi)=f(t+\rho^2\sigma,x+\rho\xi)$. Then $F_\sigma=A_\rho F_{\xi\xi}$, with $A_\rho=r(x+\rho\xi)^{-1}$. For $0<\alpha<1$,
\[
[A_\rho]_{C^\alpha(-1,1)}\le2^{1-\alpha}\rho\|(1/r)'\|_\infty.
\]
Uniform ellipticity and this uniform H\"older bound give interior Schauder estimates on nested unit cylinders \cite[Theorem~4.9]{Lieberman}. Apply them to $F$ and then $F_\sigma$, which satisfies the same equation. This bounds $F_\xi,F_\sigma,F_{\sigma\xi},F_{\sigma\sigma}$ at the centre by $C\sup|F|$. On the cylinder $D_j$ changes by $O(t)$ and time by $O(t^2)$, so the exponential in \eqref{smallt} changes by a bounded factor. All other factors are comparable on the strip, including the gauge factors. Hence
\[
|f_x|\le Ct^{-1}f,\quad |f_t|\le Ct^{-2}f,\quad |f_{tx}|\le Ct^{-3}f,\quad |f_{tt}|\le Ct^{-4}f.
\]
With $w(t)=1+t+t^{-1}$ the sum of the squared derivative ratios times $w$ is bounded by $Ct^{-21/2}e^{-c_0/t}$, integrable at zero. No higher coefficient norms occur.

For $t\ge t_0$, take a fixed cylinder of radius small enough that all its times differ from $t$ by at most $t_0/4$. Set $u=t-t_0/2>0$. The semigroup identity $f(t')=P_{t'-u}f(u)$ and the killed kernel comparison $p_v(x,z)\asymp d(x)d(z)$ for $v\in[t_0/4,3t_0/4]$, $d(x)=\min(x,1-x)$, give $\sup F\le Cf(t,x)$ on the interior strip. The kernel comparison follows for Brownian motion from positivity, the boundary point lemma \cite{ProtterWeinberger} and the semigroup property (split time in two to handle both boundary variables); the gauge comparison transfers it uniformly. The mean exit time solves $m''=-r$ with zero endpoints, so $\sup m\le1/4$. Markov and the strong Markov property give a uniform exponential survival tail. Since $f(t_0/2,\cdot)$ is uniformly bounded, the semigroup gives $f(t,x)\le Ce^{-\gamma t}$ for $t\ge t_0$. This completes \eqref{derivativeintegral}, including the spatial derivative for the baseline.

For the log ratios, the maps $y(x)$ and the coordinate perturbation $\phi(x)$ have derivatives bounded above and below by positive constants and fix the corresponding endpoints. Therefore both distances to the endpoints are comparable to the baseline distances. In \eqref{smallt} the log of the ratio of the algebraic prefactors is bounded (use $\min(1,Az)/\min(1,z)\in[\min(1,A),\max(1,A)]$). The exponent changes by at most $C/t$. At large times the sine-series first term gives $f^0_{j,L}\asymp\sin(\pi y/L)e^{-\pi^2t/L^2}$, with the higher terms controlled by $|\sin(nu)|\le n\sin u$ for $u\in[0,\pi]$. On compact positive times the same comparison, up to constants, follows from positivity and simple boundary zeros. The sine factors are comparable by the distance comparison, and the gauge adds at most $C(1+t)$. Hence
\begin{equation}\label{log}
|\log(f_j/f_j^0)|+|\log(f_j^0(t,\phi(x))/f_j^0(t,x))|\le Cw(t).
\end{equation}
This includes approaches to either boundary, not only starting points on the bump support.
\end{proof}

\subsection{A weighted semigroup bound}
Let $\mu(\dd x)=r(x)\dd x$. The killed semigroup of $r^{-1}\partial_x^2$ is symmetric in $L^2(\mu)$ by integration by parts. Also $P_t1\le Ce^{-c_0t}$, by the mean-time bound. For any forcing $S(t,x)$ with the indicated finite norm, let $e$ solve $r e_t-e_{xx}=S$ with zero boundary and initial data.
\begin{lemma}\label{weightlemma}
For either exit-side subdensity $f=f_j$,
\begin{equation}\label{weight}
 \int_0^\infty\!\int_0^1 w(t)\frac{|e(t,x)|^2}{f(t,x)}\dd\mu(x)\dd t
 \le C\int_0^\infty\!\int_0^1 w(u)\frac{|S(u,x)|^2}{r(x)^2 f(u,x)}\dd\mu(x)\dd u.
\end{equation}
\end{lemma}
\begin{proof}
For $0<u<t$, the semigroup identity gives $f(t)=P_{t-u}f(u)$. Kernel Cauchy--Schwarz then gives
\[
 \frac{|P_{t-u}(S(u)/r)|^2}{f(t)}\le
 P_{t-u}\left(\frac{|S(u)|^2}{r^2 f(u)}\right).
\]
Integrating with respect to $\mu$ and using symmetry bounds the squared $L^2(\mu)$ norm by $Ce^{-c_0(t-u)}$ times the corresponding forcing norm squared. Duhamel's formula and Minkowski's inequality yield a convolution estimate in time. Since $w(t)\le(1+t-u)w(u)$, the weighted norm is bounded by convolution with the integrable kernel $C(1+t-u)^{1/2}e^{-c_0(t-u)/2}$. Young's inequality proves \eqref{weight}. Approximation by integrable truncated forcing gives the stated generality.
\end{proof}

\subsection{Diffusivity perturbation and the full KL bound}\label{subsec:kl}
Let $I=[a,a+h]\subset[1/4,3/4]$, $\psi\in C_c^\infty(0,1)$ nonzero, and define $W_h=ch^{s+3}\psi((x-a)/h)$, $V_h=W_h'$, $v_h=W_h'''$. Thus $V_h''=v_h$. Set $r_\vartheta=1+\vartheta v_h$ and $b_\vartheta=0$, $0\le\vartheta\le1$. For small fixed $c>0$ these pairs lie in $\mathcal P_s$, and $\|1/r_1-1\|_\infty\asymp h^s$. All estimates in Lemmas~\ref{densitylemma}--\ref{weightlemma} are uniform in $\vartheta,h,a$.

Write $f_\vartheta=f_j^\vartheta$, let $\mathcal X=C_0((0,1))$ be the continuous functions on $[0,1]$ vanishing at the endpoints, and
\[
 \mathcal B=C_0([0,\infty);\mathcal X)\cap L^1((0,\infty);\mathcal X),\qquad
 \|u\|_{\mathcal B}=\sup_{t\ge0}\norm{u(t)}+\int_0^\infty\norm{u(t)}\dd t,
\]
where $C_0$ in time means continuous and vanishing at infinity.
\begin{proposition}\label{paramdiff}
For either channel, $\vartheta\mapsto f_\vartheta-f_0$ belongs to $C^1([0,1];\mathcal B)$, with one-sided derivatives at the endpoints, and
\[
 \dot f_\vartheta(t)=-\int_0^tP^{\vartheta}_{t-u}\left(\frac{v_h}{r_\vartheta}\partial_u f_\vartheta(u)\right)\dd u.
\]
\end{proposition}
No claim is made that $f_\vartheta$ itself belongs to $\mathcal B$; the boundary impulse is singular as $t\downarrow0$.
\begin{proof}
The source $g_\vartheta(u)=v_h\partial_u f_\vartheta(u)$ is $\mathcal X$-valued, continuous for $u>0$, and bounded by an integrable scalar envelope $G(u)$ independent of $\vartheta$: by Lemma~\ref{densitylemma} and its proof one can take $C\norm{v_h}u^{-7/2}e^{-c/u}$ near zero and $C\norm{v_h}e^{-\gamma u}$ in the tail. Thus $g_\vartheta$ extends by zero at $u=0$. Put $U_\vartheta(z,x)=\int_0^\infty e^{-zt}f_\vartheta(t,x)\dd t$. The backward channel equation is $U_\vartheta''=zr_\vartheta U_\vartheta$, with endpoint data independent of $\vartheta$, so for $z>0$
\[
(zr_{\vartheta+\epsilon}-\partial_x^2)\frac{U_{\vartheta+\epsilon}-U_\vartheta}{\epsilon}=-zv_hU_\vartheta.
\]
On the support of $v_h$ the density vanishes as $t\downarrow0$, and integration by parts gives $zv_hU_\vartheta=\int_0^\infty e^{-zu}g_\vartheta(u)\dd u$. The Laplace transform of $-\int_0^tP^{\vartheta+\epsilon}_{t-u}(g_\vartheta(u)/r_{\vartheta+\epsilon})\dd u$ solves the same zero-Dirichlet resolvent equation, uniquely by the maximum principle. Laplace uniqueness for each interior $x$ and time continuity identify this expression with the exact difference quotient $(f_{\vartheta+\epsilon}-f_\vartheta)/\epsilon$ for all $t>0$; at the endpoints both sides vanish at positive times.

The survival estimate gives a uniform integrable convolution envelope $K(t)=C\int_0^te^{-\gamma(t-u)}G(u)\dd u$, which is continuous, tends to zero at zero and at infinity, and has finite integral. Hence every difference quotient lies in $\mathcal B$ with a uniform bound, $\vartheta\mapsto f_\vartheta-f_0$ is Lipschitz in $\mathcal B$, and the densities converge uniformly on compact positive-time cylinders.

For the limit, write $a_\vartheta=1/r_\vartheta$. For $q\in C_c^\infty(0,1)$ the variation-of-constants identity
\[
 P_t^\eta q-P_t^\vartheta q=\int_0^tP_{t-u}^\eta(a_\eta-a_\vartheta)\partial_x^2P_u^\vartheta q\dd u
\]
holds, since $P_u^\vartheta q$ lies in both generator domains and $\partial_x^2P_u^\vartheta q=r_\vartheta P_u^\vartheta(a_\vartheta q'')$. The integrand is bounded by $C\norm{a_\eta-a_\vartheta}\norm{q''}$, which gives convergence uniformly for $t\in[0,T]$; contraction and density extend it to every $q\in\mathcal X$, uniformly on compact sets of $\mathcal X$. On any compact positive-time interval, interior Schauder estimates on a slightly larger strip give uniform parabolic H\"older bounds on $\partial_tf_\eta$, so uniform convergence of $f_\eta$ implies uniform convergence of $\partial_tf_\eta$ on the support of $v_h$, and $g_\eta\to g_\vartheta$ uniformly in $\mathcal X$ there. Apply the semigroup convergence on the compact image of each such time interval under $u\mapsto g_\vartheta(u)/r_\vartheta$ in the quotient formula, discarding $u$ near zero by the integrability of $G$. This gives convergence to the displayed derivative uniformly on finite time intervals, and the envelope $K$ controls the supremum and $L^1$ tails, so the convergence holds in $\mathcal B$. The same argument gives continuity of the derivative in $\vartheta$.
\end{proof}
Consequently
\begin{equation}\label{diffpde}
(r_\vartheta\partial_t-\partial_x^2)\dot f=-v_h f_t
\end{equation}
with zero initial and boundary data, in the mild sense and classically for positive times in the interior. No differentiation of the boundary impulse is involved.

With $f=f_j^\vartheta$ and $r=r_\vartheta$, the following cancellation holds.
The localized primitive removes two spatial derivatives from the forcing. Put $e=\dot f-V_h f_t+2W_h f_{tx}$. Using $f_{txx}=r f_{tt}$ and $(r\partial_t-\partial_x^2)f_{tx}=-r'f_{tt}$ gives the exact equation
\begin{equation}\label{cancellation}
 (r\partial_t-\partial_x^2)e=-(4rV_h+2r'W_h)f_{tt}.
\end{equation}
The correction terms vanish at the boundaries and at $t=0$ because they are supported in $I$. From \eqref{derivativeintegral}, their squared weighted norms are bounded by $Ch^{2s+5}$ and $Ch^{2s+7}$. The forcing in \eqref{cancellation} has squared weighted norm $O(h^{2s+5})$ since $\|V_h\|_\infty\le Ch^{s+2}$, $\|W_h\|_\infty\le Ch^{s+3}$ and $|I|=h$. Lemma~\ref{weightlemma} therefore yields
\begin{equation}\label{fisherpath}
 \sum_{j=0}^1\int_0^\infty\!\int_0^1 w(t)\frac{|\partial_\vartheta f_j^\vartheta|^2}{f_j^\vartheta}\dd x\dd t\le Ch^{2s+5}.
\end{equation}
This is a bound for the full exit-density derivative, not merely for a moment or a Laplace transform.

We use an inequality of the type in \cite{WongShen}: for positive $a,b$,
\[
 a\log(a/b)-a+b\le 2(1+|\log(a/b)|)(\sqrt a-\sqrt b)^2.
\]
Indeed, with $x=\sqrt{a/b}$ and $F(x)=2x^2\log x-x^2+1$ the left side is $bF(x)$. Since $F(1)=F'(1)=0$ and $F''(x)=4(1+\log x)$, Taylor's formula with integral remainder, together with $|\log\xi|\le|\log x|$ for $\xi$ between $1$ and $x$, gives $F(x)\le2(1+|\log x|)(x-1)^2\le2(1+|\log(a/b)|)(x-1)^2$, and $b(x-1)^2=(\sqrt a-\sqrt b)^2$. Since $f^1,f^0$ each integrate to one over $(x,j,t)$, Lemma~\ref{densitylemma} and Cauchy--Schwarz in $\vartheta$ imply
\begin{align}
 \KL(P_1,P_0)&\le C\sum_j\int\!\int w(t)(\sqrt{f_j^1}-\sqrt{f_j^0})^2\dd x\dd t\notag\\
 &\le \frac C4\int_0^1\sum_j\int\!\int w(t)\frac{|\partial_\vartheta f_j^\vartheta|^2}{f_j^\vartheta}\dd x\dd t\dd\vartheta
 \le C h^{2s+5}.\label{KLfull}
\end{align}
In particular the small-time and long-time tails are included in the estimate. A bound only on a truncated likelihood would not suffice for this conclusion.

\subsection{Drift perturbation and Fano's inequality}
For the drift, use the smooth increasing map $\phi_\vartheta(x)=x+\vartheta ch^{s+2}\psi((x-a)/h)$, fixing both endpoints. The diffusion obtained by applying $\phi_\vartheta^{-1}$ to Brownian motion of generator $\partial_y^2$ has
\begin{equation}\label{coord}
 D_\vartheta=(\phi_\vartheta')^{-2},\quad
 b_\vartheta=-\phi_\vartheta''/(\phi_\vartheta')^3,\quad
 g_\vartheta=-\phi_\vartheta''/\phi_\vartheta'.
\end{equation}
These equations follow by applying It\^o's formula, or by testing the generator on $u\circ\phi_\vartheta^{-1}$. The coefficients lie in $\mathcal P_s$; both drift differences have size comparable to $h^s$. The joint density is exactly $f_j^0(t,\phi_\vartheta(x))$. Its derivative in $\vartheta$ is $ch^{s+2}\psi((x-a)/h)f_{j,x}^0(t,\phi_\vartheta(x))$. The baseline spatial-derivative estimate of Lemma~\ref{densitylemma} applies on a slightly enlarged interior strip (the proof works on any fixed compact interior interval). The log-ratio assertion then gives \eqref{KLfull} for this family as well.

Pack $K_h\asymp h^{-1}$ disjoint intervals, as in Section 3. The diffusivities in the first family and the drifts in the second are pairwise separated by $c_2h^s$. The full $N$-trial divergence to the common Brownian baseline is at most $CNh^{2s+5}$. With $h=c_3t_N^{1/(2s+5)}$, Fano's inequality gives a nonvanishing probability of sup-norm error at least a constant times $h^s$. This proves the lower half of \eqref{joint_rate}, and hence the nonadaptive claims of Theorem~\ref{main}. These alternatives also prove sharpness of the deterministic two-moment modulus in Section 4: for the reciprocal-diffusivity family, $p=x$ and $m=m_0-\vartheta V_h$ exactly, since $m_0^{\prime\prime}=-1$ and $V_h^{\prime\prime}=v_h$ with zero endpoint data. For the coordinate family, $p=\phi_\vartheta$ and $m=\phi_\vartheta(1-\phi_\vartheta)/2$. Both profile perturbations are $O(h^{s+2})$ while the indicated coefficient separation is of order $h^s$.

\subsection{Local information asymptotics and numerical comparison}
We keep the diffusivity family $r_\vartheta=1+\vartheta v_h$, $b_\vartheta=0$, of Section~\ref{subsec:kl}. For a bump centred at a fixed $x_0\in(0,1)$, with the estimates of Lemma~\ref{densitylemma} taken on a fixed compact interior strip containing its support, let $a=x_0-h/2$. The information weights are evaluated at the Brownian baseline. Write $\dot f_j=\partial_\vartheta f_j^\vartheta|_{\vartheta=0}$ and define
\[
\mathcal I_h=\sum_j\int_0^\infty\!\int_0^1\frac{|\dot f_j|^2}{f_j^0}\,dx\,dt.
\]
\begin{proposition}[Local information constant]\label{prop:local} Under Lemmas~\ref{densitylemma} and~\ref{weightlemma}, the local Fisher information of the diffusivity family at the Brownian baseline satisfies
\begin{equation}\label{limit}
\lim_{h\downarrow0}h^{-2s-5}\mathcal I_h=c^2\|\psi'\|_2^2\sum_j\int_0^\infty \frac{|f_{j,t}^0(t,x_0)|^2}{f_j^0(t,x_0)}\,dt.
\end{equation}
\end{proposition}
\begin{proof} Suppress the channel index. Let $\mathcal H=L^2(w\,dx\,dt/f^0)$. The cancellation above gives $\dot f=V_h f_t^0-2W_h f_{tx}^0+e_h$, with $(\partial_t-\partial_x^2)e_h=-4V_h f_{tt}^0$. The $W_h$ term is $O(h^{s+7/2})$ in $\mathcal H$. Set $S_h=-4h^{-s-5/2}V_h f_{tt}^0$. Its $\mathcal H$ norm is uniformly bounded. By the uniform time envelopes in Lemma~\ref{densitylemma} its norm outside $u\in[\eta,T]$ tends uniformly to zero as $\eta\downarrow0$, $T\uparrow\infty$. The normalized error is $\int_0^tP_{t-u}S_h(u)du$. For delay $v=t-u$, the kernel estimate of Lemma~\ref{weightlemma} bounds the weighted norm by convolution with $k(v)=C(1+v)^{1/2}e^{-\gamma v/2}$. Therefore the contribution of $v<\delta$ has operator norm at most $\int_0^\delta k(v)dv=O(\delta)$; the contribution of $v>R$ has norm at most $\int_R^\infty k(v)dv=o_R(1)$. The forcing-time tails are controlled by the same bound with the full kernel.

On the remaining domain $u\in[\eta,T]$, $v\in[\delta,R]$, the normalized forcing has $L^1(dx)$ norm $O_{\eta,T}(\sqrt h)$, since $h^{-s-5/2}V_h$ is $O(h^{-1/2})$ on an interval of length $h$. The fixed-positive-time killed kernel satisfies $p_v(x,y)\le C_{\delta,R}d(x)d(y)$. Hence the corresponding Duhamel contribution is bounded by $C\sqrt h\,d(x)$ and is supported in $t\in[\eta+\delta,T+R]$. There $f^0(t,x)\ge C^{-1}d(x)$, so its $\mathcal H$ norm is $O(\sqrt h)$. First let $h\downarrow0$ with cutoffs fixed, then remove the delay and forcing-time cutoffs. This gives $\|e_h\|_{\mathcal H}=o(h^{s+5/2})$.

Since $w\ge1$ the same little-$o$ holds in the unweighted information norm. The leading term has bounded normalized norm. Substitute $x=a+hu$ in its squared norm and apply dominated convergence using Lemma~\ref{densitylemma}; this proves \eqref{limit}. \end{proof}
The proposition is a local Fisher limit, not a finite-amplitude KL asymptotic. The half-line analogue \cite{BorodinSalminen} has squared time-score expectation $42/x^4$, obtained from $x^2/(4T)\sim\operatorname{Gamma}(1/2,1)$ and the score $(4/x^2)Y(Y-3/2)$; this explains the strong location dependence without identifying the half-line and finite-interval constants.

\begin{figure}[htbp]
\centering
\begin{tikzpicture}
\begin{semilogxaxis}[width=.89\linewidth,height=.55\linewidth,xmin=3e-4,xmax=4,ymin=0,xlabel={Exit time $t$},ylabel={Normalized information per log-time unit},legend style={font=\scriptsize,at={(0.98,0.98)},anchor=north east},grid=major,grid style={gray!20}]
\addplot[black,thick] coordinates {(3.017088e-04,7.460839e-81) (3.232677e-04,4.934397e-75) (3.463670e-04,1.318689e-69) (3.711169e-04,1.512334e-64)
(3.976354e-04,7.872529e-60) (4.260487e-04,1.959989e-55) (4.564923e-04,2.450399e-51) (4.891114e-04,1.609908e-47)
(5.240612e-04,5.798963e-44) (5.615084e-04,1.191379e-40) (6.016314e-04,1.448488e-37) (6.446215e-04,1.078680e-34)
(6.906834e-04,5.080889e-32) (7.400367e-04,1.559878e-29) (7.929166e-04,3.210143e-27) (8.495751e-04,4.545928e-25)
(9.102821e-04,4.539671e-23) (9.753270e-04,3.270971e-21) (1.045020e-03,1.737320e-19) (1.119692e-03,6.939533e-18)
(1.199701e-03,2.124024e-16) (1.285427e-03,5.069561e-15) (1.377278e-03,9.591175e-14) (1.475692e-03,1.460525e-12)
(1.581139e-03,1.815908e-11) (1.694120e-03,1.868235e-10) (1.815175e-03,1.610448e-09) (1.944880e-03,1.176814e-08)
(2.083853e-03,7.369688e-08) (2.232756e-03,3.995692e-07) (2.392299e-03,1.893499e-06) (2.563243e-03,7.912649e-06)
(2.746401e-03,2.940083e-05) (2.942648e-03,9.788902e-05) (3.152917e-03,2.941546e-04) (3.378211e-03,8.031625e-04)
(3.619604e-03,2.005112e-03) (3.878245e-03,4.603803e-03) (4.155368e-03,9.774602e-03) (4.452293e-03,1.928786e-02)
(4.770435e-03,3.553993e-02) (5.111310e-03,6.141827e-02) (5.476543e-03,9.995232e-02) (5.867874e-03,1.537589e-01)
(6.287167e-03,2.243662e-01) (6.736422e-03,3.115644e-01) (7.217778e-03,4.129589e-01) (7.733530e-03,5.238740e-01)
(8.286135e-03,6.376778e-01) (8.878227e-03,7.464978e-01) (9.512628e-03,8.421980e-01) (1.019236e-02,9.174306e-01)
(1.092066e-02,9.665625e-01) (1.170101e-02,9.863195e-01) (1.253711e-02,9.760575e-01) (1.343296e-02,9.376563e-01)
(1.439282e-02,8.750964e-01) (1.542127e-02,7.938288e-01) (1.652321e-02,7.000592e-01) (1.770389e-02,6.000611e-01)
(1.896894e-02,4.996020e-01) (2.032438e-02,4.035322e-01) (2.177667e-02,3.155514e-01) (2.333274e-02,2.381387e-01)
(2.500000e-02,1.726157e-01) (2.565834e-02,1.511144e-01) (2.633403e-02,1.313382e-01) (2.702750e-02,1.132579e-01)
(2.773924e-02,9.683211e-02) (2.846972e-02,8.200824e-02) (2.921943e-02,6.872473e-02) (2.998889e-02,5.691242e-02)
(3.077861e-02,4.649616e-02) (3.158913e-02,3.739620e-02) (3.242099e-02,2.952957e-02) (3.327476e-02,2.281130e-02)
(3.415101e-02,1.715551e-02) (3.505033e-02,1.247644e-02) (3.597334e-02,8.689328e-03) (3.692065e-02,5.711142e-03)
(3.789291e-02,3.461280e-03) (3.889078e-02,1.862101e-03) (3.991492e-02,8.393850e-04) (4.096603e-02,3.226909e-04)
(4.204482e-02,2.456341e-04) (4.315202e-02,5.460831e-04) (4.428838e-02,1.166286e-03) (4.545466e-02,2.052934e-03)
(4.665165e-02,3.157164e-03) (4.788016e-02,4.434519e-03) (4.914103e-02,5.844861e-03) (5.043510e-02,7.352240e-03)
(5.176325e-02,8.924748e-03) (5.312637e-02,1.053433e-02) (5.452539e-02,1.215657e-02) (5.596125e-02,1.377052e-02)
(5.743492e-02,1.535838e-02) (5.894740e-02,1.690535e-02) (6.049970e-02,1.839932e-02) (6.209289e-02,1.983066e-02)
(6.372803e-02,2.119194e-02) (6.540623e-02,2.247772e-02) (6.712863e-02,2.368431e-02) (6.889638e-02,2.480951e-02)
(7.071068e-02,2.585245e-02) (7.257276e-02,2.681332e-02) (7.448387e-02,2.769326e-02) (7.644532e-02,2.849409e-02)
(7.845841e-02,2.921824e-02) (8.052452e-02,2.986854e-02) (8.264503e-02,3.044814e-02) (8.482139e-02,3.096033e-02)
(8.705506e-02,3.140854e-02) (8.934755e-02,3.179617e-02) (9.170040e-02,3.212654e-02) (9.411522e-02,3.240290e-02)
(9.659363e-02,3.262829e-02) (9.913731e-02,3.280557e-02) (1.017480e-01,3.293739e-02) (1.044274e-01,3.302617e-02)
(1.071773e-01,3.307411e-02) (1.099997e-01,3.308316e-02) (1.128964e-01,3.305506e-02) (1.158694e-01,3.299134e-02)
(1.189207e-01,3.289335e-02) (1.220523e-01,3.276225e-02) (1.252664e-01,3.259906e-02) (1.285652e-01,3.240466e-02)
(1.319508e-01,3.217983e-02) (1.354256e-01,3.192526e-02) (1.389918e-01,3.164158e-02) (1.426520e-01,3.132936e-02)
(1.464086e-01,3.098917e-02) (1.502641e-01,3.062155e-02) (1.542211e-01,3.022705e-02) (1.582823e-01,2.980626e-02)
(1.624505e-01,2.935978e-02) (1.667284e-01,2.888829e-02) (1.711190e-01,2.839248e-02) (1.756252e-01,2.787314e-02)
(1.802501e-01,2.733111e-02) (1.849968e-01,2.676732e-02) (1.898684e-01,2.618275e-02) (1.948684e-01,2.557849e-02)
(2.000000e-01,2.495568e-02) (2.076313e-01,2.402834e-02) (2.155538e-01,2.306902e-02) (2.237786e-01,2.208201e-02)
(2.323173e-01,2.107185e-02) (2.411817e-01,2.004333e-02) (2.503844e-01,1.900148e-02) (2.599382e-01,1.795146e-02)
(2.698566e-01,1.689855e-02) (2.801534e-01,1.584809e-02) (2.908431e-01,1.480541e-02) (3.019407e-01,1.377576e-02)
(3.134617e-01,1.276426e-02) (3.254223e-01,1.177583e-02) (3.378394e-01,1.081512e-02) (3.507302e-01,9.886444e-03)
(3.641128e-01,8.993746e-03) (3.780062e-01,8.140525e-03) (3.924296e-01,7.329796e-03) (4.074034e-01,6.564058e-03)
(4.229485e-01,5.845262e-03) (4.390868e-01,5.174794e-03) (4.558409e-01,4.553473e-03) (4.732342e-01,3.981551e-03)
(4.912912e-01,3.458734e-03) (5.100372e-01,2.984205e-03) (5.294985e-01,2.556668e-03) (5.497024e-01,2.174388e-03)
(5.706772e-01,1.835251e-03) (5.924523e-01,1.536821e-03) (6.150582e-01,1.276409e-03) (6.385268e-01,1.051137e-03)
(6.628908e-01,8.580059e-04) (6.881845e-01,6.939633e-04) (7.144433e-01,5.559631e-04) (7.417040e-01,4.410225e-04)
(7.700049e-01,3.462717e-04) (7.993857e-01,2.689952e-04) (8.298875e-01,2.066650e-04) (8.615532e-01,1.569642e-04)
(8.944272e-01,1.178028e-04) (9.285555e-01,8.732400e-05) (9.639860e-01,6.390430e-05) (1.000768e+00,4.614576e-05)
(1.038954e+00,3.286380e-05) (1.078597e+00,2.307057e-05) (1.119753e+00,1.595568e-05) (1.162479e+00,1.086529e-05)
(1.206835e+00,7.280800e-06) (1.252884e+00,4.798026e-06) (1.300690e+00,3.107525e-06) (1.350320e+00,1.976733e-06)
(1.401843e+00,1.234140e-06) (1.455333e+00,7.557082e-07) (1.510864e+00,4.535190e-07) (1.568513e+00,2.665353e-07)
(1.628362e+00,1.532799e-07) (1.690495e+00,8.618417e-08) (1.754998e+00,4.733777e-08) (1.821963e+00,2.537690e-08)
(1.891483e+00,1.326530e-08) (1.963656e+00,6.755001e-09) (2.038582e+00,3.347572e-09) (2.116368e+00,1.612799e-09)
(2.197121e+00,7.545854e-10) (2.280956e+00,3.424754e-10) (2.367989e+00,1.506049e-10) (2.458344e+00,6.409355e-11)
(2.552146e+00,2.636404e-11) (2.649527e+00,1.046811e-11) (2.750624e+00,4.006799e-12) (2.855579e+00,1.476361e-12)
(2.964538e+00,5.229039e-13) (3.077655e+00,1.777587e-13) (3.195087e+00,5.790812e-14) (3.317001e+00,1.804853e-14)
(3.443567e+00,5.372853e-15) (3.574961e+00,1.524994e-15) (3.711370e+00,4.119473e-16) (3.852983e+00,1.057074e-16)
(4.000000e+00,2.571627e-17)};
\addlegendentry{centre 0.5 (92.40\% before $0.025$)}
\addplot[blue!70!black,thick] coordinates {(3.017088e-04,1.437758e-36) (3.232677e-04,8.841249e-34) (3.463670e-04,3.492268e-31) (3.711169e-04,9.121158e-29)
(3.976354e-04,1.618352e-26) (4.260487e-04,2.000420e-24) (4.564923e-04,1.763642e-22) (4.891114e-04,1.133657e-20)
(5.240612e-04,5.423114e-19) (5.615084e-04,1.968093e-17) (6.016314e-04,5.516520e-16) (6.446215e-04,1.214500e-14)
(6.906834e-04,2.133355e-13) (7.400367e-04,3.034204e-12) (7.929166e-04,3.542538e-11) (8.495751e-04,3.439232e-10)
(9.102821e-04,2.810053e-09) (9.753270e-04,1.954187e-08) (1.045020e-03,1.168939e-07) (1.119692e-03,6.073944e-07)
(1.199701e-03,2.766966e-06) (1.285427e-03,1.114628e-05) (1.377278e-03,4.002607e-05) (1.475692e-03,1.290941e-04)
(1.581139e-03,3.765883e-04) (1.694120e-03,1.000158e-03) (1.815175e-03,2.433123e-03) (1.944880e-03,5.452904e-03)
(2.083853e-03,1.131788e-02) (2.232756e-03,2.186366e-02) (2.392299e-03,3.949112e-02) (2.563243e-03,6.698123e-02)
(2.746401e-03,1.071050e-01) (2.942648e-03,1.620581e-01) (3.152917e-03,2.328195e-01) (3.378211e-03,3.185863e-01)
(3.619604e-03,4.164465e-01) (3.878245e-03,5.214099e-01) (4.155368e-03,6.268349e-01) (4.452293e-03,7.251916e-01)
(4.770435e-03,8.090180e-01) (5.111310e-03,8.718865e-01) (5.476543e-03,9.092018e-01) (5.867874e-03,9.187022e-01)
(6.287167e-03,9.006058e-01) (6.736422e-03,8.574182e-01) (7.217778e-03,7.934737e-01) (7.733530e-03,7.143162e-01)
(8.286135e-03,6.260261e-01) (8.878227e-03,5.345890e-01) (9.512628e-03,4.453709e-01) (1.019236e-02,3.627403e-01)
(1.092066e-02,2.898483e-01) (1.170101e-02,2.285613e-01) (1.253711e-02,1.795275e-01) (1.343296e-02,1.423475e-01)
(1.439282e-02,1.158153e-01) (1.542127e-02,9.819247e-02) (1.652321e-02,8.748301e-02) (1.770389e-02,8.167637e-02)
(1.896894e-02,7.893963e-02) (2.032438e-02,7.774664e-02) (2.177667e-02,7.694315e-02) (2.333274e-02,7.575537e-02)
(2.500000e-02,7.375476e-02) (2.565834e-02,7.275313e-02) (2.633403e-02,7.161401e-02) (2.702750e-02,7.034159e-02)
(2.773924e-02,6.894303e-02) (2.846972e-02,6.742789e-02) (2.921943e-02,6.580756e-02) (2.998889e-02,6.409483e-02)
(3.077861e-02,6.230340e-02) (3.158913e-02,6.044746e-02) (3.242099e-02,5.854138e-02) (3.327476e-02,5.659934e-02)
(3.415101e-02,5.463512e-02) (3.505033e-02,5.266184e-02) (3.597334e-02,5.069182e-02) (3.692065e-02,4.873644e-02)
(3.789291e-02,4.680602e-02) (3.889078e-02,4.490982e-02) (3.991492e-02,4.305596e-02) (4.096603e-02,4.125144e-02)
(4.204482e-02,3.950217e-02) (4.315202e-02,3.781300e-02) (4.428838e-02,3.618778e-02) (4.545466e-02,3.462943e-02)
(4.665165e-02,3.314001e-02) (4.788016e-02,3.172079e-02) (4.914103e-02,3.037237e-02) (5.043510e-02,2.909472e-02)
(5.176325e-02,2.788729e-02) (5.312637e-02,2.674905e-02) (5.452539e-02,2.567862e-02) (5.596125e-02,2.467428e-02)
(5.743492e-02,2.373407e-02) (5.894740e-02,2.285582e-02) (6.049970e-02,2.203721e-02) (6.209289e-02,2.127578e-02)
(6.372803e-02,2.056904e-02) (6.540623e-02,1.991439e-02) (6.712863e-02,1.930923e-02) (6.889638e-02,1.875096e-02)
(7.071068e-02,1.823696e-02) (7.257276e-02,1.776463e-02) (7.448387e-02,1.733140e-02) (7.644532e-02,1.693470e-02)
(7.845841e-02,1.657203e-02) (8.052452e-02,1.624090e-02) (8.264503e-02,1.593886e-02) (8.482139e-02,1.566351e-02)
(8.705506e-02,1.541248e-02) (8.934755e-02,1.518346e-02) (9.170040e-02,1.497418e-02) (9.411522e-02,1.478243e-02)
(9.659363e-02,1.460606e-02) (9.913731e-02,1.444298e-02) (1.017480e-01,1.429117e-02) (1.044274e-01,1.414869e-02)
(1.071773e-01,1.401368e-02) (1.099997e-01,1.388437e-02) (1.128964e-01,1.375908e-02) (1.158694e-01,1.363624e-02)
(1.189207e-01,1.351436e-02) (1.220523e-01,1.339207e-02) (1.252664e-01,1.326811e-02) (1.285652e-01,1.314134e-02)
(1.319508e-01,1.301071e-02) (1.354256e-01,1.287530e-02) (1.389918e-01,1.273430e-02) (1.426520e-01,1.258701e-02)
(1.464086e-01,1.243283e-02) (1.502641e-01,1.227127e-02) (1.542211e-01,1.210194e-02) (1.582823e-01,1.192456e-02)
(1.624505e-01,1.173891e-02) (1.667284e-01,1.154490e-02) (1.711190e-01,1.134248e-02) (1.756252e-01,1.113172e-02)
(1.802501e-01,1.091273e-02) (1.849968e-01,1.068570e-02) (1.898684e-01,1.045089e-02) (1.948684e-01,1.020862e-02)
(2.000000e-01,9.959255e-03) (2.076313e-01,9.588382e-03) (2.155538e-01,9.205075e-03) (2.237786e-01,8.810926e-03)
(2.323173e-01,8.407675e-03) (2.411817e-01,7.997187e-03) (2.503844e-01,7.581429e-03) (2.599382e-01,7.162445e-03)
(2.698566e-01,6.742328e-03) (2.801534e-01,6.323201e-03) (2.908431e-01,5.907184e-03) (3.019407e-01,5.496370e-03)
(3.134617e-01,5.092801e-03) (3.254223e-01,4.698437e-03) (3.378394e-01,4.315133e-03) (3.507302e-01,3.944612e-03)
(3.641128e-01,3.588446e-03) (3.780062e-01,3.248030e-03) (3.924296e-01,2.924568e-03) (4.074034e-01,2.619056e-03)
(4.229485e-01,2.332272e-03) (4.390868e-01,2.064769e-03) (4.558409e-01,1.816874e-03) (4.732342e-01,1.588688e-03)
(4.912912e-01,1.380092e-03) (5.100372e-01,1.190762e-03) (5.294985e-01,1.020179e-03) (5.497024e-01,8.676518e-04)
(5.706772e-01,7.323371e-04) (5.924523e-01,6.132632e-04) (6.150582e-01,5.093571e-04) (6.385268e-01,4.194705e-04)
(6.628908e-01,3.424075e-04) (6.881845e-01,2.769500e-04) (7.144433e-01,2.218829e-04) (7.417040e-01,1.760164e-04)
(7.700049e-01,1.382054e-04) (7.993857e-01,1.073668e-04) (8.298875e-01,8.249193e-05) (8.615532e-01,6.265648e-05)
(8.944272e-01,4.702659e-05) (9.285555e-01,3.486154e-05) (9.639860e-01,2.551351e-05) (1.000768e+00,1.842476e-05)
(1.038954e+00,1.312261e-05) (1.078597e+00,9.212892e-06) (1.119753e+00,6.372230e-06) (1.162479e+00,4.339695e-06)
(1.206835e+00,2.908325e-06) (1.252884e+00,1.916797e-06) (1.300690e+00,1.241602e-06) (1.350320e+00,7.899042e-07)
(1.401843e+00,4.932359e-07) (1.455333e+00,3.020742e-07) (1.510864e+00,1.813136e-07) (1.568513e+00,1.065789e-07)
(1.628362e+00,6.130428e-08) (1.690495e+00,3.447699e-08) (1.754998e+00,1.894149e-08) (1.821963e+00,1.015682e-08)
(1.891483e+00,5.310790e-09) (1.963656e+00,2.705207e-09) (2.038582e+00,1.341063e-09) (2.116368e+00,6.463314e-10)
(2.197121e+00,3.025189e-10) (2.280956e+00,1.373587e-10) (2.367989e+00,6.043156e-11) (2.458344e+00,2.573079e-11)
(2.552146e+00,1.058967e-11) (2.649527e+00,4.207161e-12) (2.750624e+00,1.611348e-12) (2.855579e+00,5.941239e-13)
(2.964538e+00,2.105828e-13) (3.077655e+00,7.164304e-14) (3.195087e+00,2.335889e-14) (3.317001e+00,7.287081e-15)
(3.443567e+00,2.171440e-15) (3.574961e+00,6.169879e-16) (3.711370e+00,1.668602e-16) (3.852983e+00,4.287052e-17)
(4.000000e+00,1.044352e-17)};
\addlegendentry{centre 0.35 (93.68\% before $0.025$)}
\addplot[red!70!black,thick] coordinates {(3.017088e-04,1.728869e-25) (3.232677e-04,1.796761e-23) (3.463670e-04,1.348690e-21) (3.711169e-04,7.467816e-20)
(3.976354e-04,3.110943e-18) (4.260487e-04,9.931176e-17) (4.564923e-04,2.471673e-15) (4.891114e-04,4.873600e-14)
(5.240612e-04,7.728832e-13) (5.615084e-04,9.997707e-12) (6.016314e-04,1.068896e-10) (6.446215e-04,9.562677e-10)
(6.906834e-04,7.241870e-09) (7.400367e-04,4.692957e-08) (7.929166e-04,2.628839e-07) (8.495751e-04,1.285041e-06)
(9.102821e-04,5.530383e-06) (9.753270e-04,2.112898e-05) (1.045020e-03,7.221922e-05) (1.119692e-03,2.224457e-04)
(1.199701e-03,6.216287e-04) (1.285427e-03,1.586055e-03) (1.377278e-03,3.716612e-03) (1.475692e-03,8.042792e-03)
(1.581139e-03,1.615566e-02) (1.694120e-03,3.026740e-02) (1.815175e-03,5.312386e-02) (1.944880e-03,8.771292e-02)
(2.083853e-03,1.367618e-01) (2.232756e-03,2.020877e-01) (2.392299e-03,2.839365e-01) (2.563243e-03,3.804799e-01)
(2.746401e-03,4.876306e-01) (2.942648e-03,5.992647e-01) (3.152917e-03,7.078460e-01) (3.378211e-03,8.053451e-01)
(3.619604e-03,8.842761e-01) (3.878245e-03,9.386536e-01) (4.155368e-03,9.647001e-01) (4.452293e-03,9.611989e-01)
(4.770435e-03,9.294695e-01) (5.111310e-03,8.730118e-01) (5.476543e-03,7.969207e-01) (5.867874e-03,7.071900e-01)
(6.287167e-03,6.100228e-01) (6.736422e-03,5.112395e-01) (7.217778e-03,4.158395e-01) (7.733530e-03,3.277382e-01)
(8.286135e-03,2.496711e-01) (8.878227e-03,1.832342e-01) (9.512628e-03,1.290208e-01) (1.019236e-02,8.681156e-02)
(1.092066e-02,5.578107e-02) (1.170101e-02,3.469277e-02) (1.253711e-02,2.206681e-02) (1.343296e-02,1.631467e-02)
(1.439282e-02,1.584266e-02) (1.542127e-02,1.912998e-02) (1.652321e-02,2.478744e-02) (1.770389e-02,3.160155e-02)
(1.896894e-02,3.856576e-02) (2.032438e-02,4.489883e-02) (2.177667e-02,5.004951e-02) (2.333274e-02,5.368702e-02)
(2.500000e-02,5.567851e-02) (2.565834e-02,5.600394e-02) (2.633403e-02,5.610594e-02) (2.702750e-02,5.599348e-02)
(2.773924e-02,5.567741e-02) (2.846972e-02,5.517014e-02) (2.921943e-02,5.448532e-02) (2.998889e-02,5.363755e-02)
(3.077861e-02,5.264211e-02) (3.158913e-02,5.151464e-02) (3.242099e-02,5.027099e-02) (3.327476e-02,4.892690e-02)
(3.415101e-02,4.749789e-02) (3.505033e-02,4.599903e-02) (3.597334e-02,4.444485e-02) (3.692065e-02,4.284916e-02)
(3.789291e-02,4.122499e-02) (3.889078e-02,3.958451e-02) (3.991492e-02,3.793898e-02) (4.096603e-02,3.629872e-02)
(4.204482e-02,3.467306e-02) (4.315202e-02,3.307038e-02) (4.428838e-02,3.149812e-02) (4.545466e-02,2.996277e-02)
(4.665165e-02,2.846993e-02) (4.788016e-02,2.702436e-02) (4.914103e-02,2.562999e-02) (5.043510e-02,2.429000e-02)
(5.176325e-02,2.300686e-02) (5.312637e-02,2.178240e-02) (5.452539e-02,2.061783e-02) (5.596125e-02,1.951382e-02)
(5.743492e-02,1.847058e-02) (5.894740e-02,1.748782e-02) (6.049970e-02,1.656491e-02) (6.209289e-02,1.570084e-02)
(6.372803e-02,1.489431e-02) (6.540623e-02,1.414375e-02) (6.712863e-02,1.344736e-02) (6.889638e-02,1.280315e-02)
(7.071068e-02,1.220899e-02) (7.257276e-02,1.166258e-02) (7.448387e-02,1.116156e-02) (7.644532e-02,1.070346e-02)
(7.845841e-02,1.028578e-02) (8.052452e-02,9.905969e-03) (8.264503e-02,9.561473e-03) (8.482139e-02,9.249740e-03)
(8.705506e-02,8.968240e-03) (8.934755e-02,8.714478e-03) (9.170040e-02,8.486010e-03) (9.411522e-02,8.280451e-03)
(9.659363e-02,8.095492e-03) (9.913731e-02,7.928904e-03) (1.017480e-01,7.778552e-03) (1.044274e-01,7.642397e-03)
(1.071773e-01,7.518505e-03) (1.099997e-01,7.405052e-03) (1.128964e-01,7.300328e-03) (1.158694e-01,7.202738e-03)
(1.189207e-01,7.110806e-03) (1.220523e-01,7.023172e-03) (1.252664e-01,6.938596e-03) (1.285652e-01,6.855952e-03)
(1.319508e-01,6.774229e-03) (1.354256e-01,6.692527e-03) (1.389918e-01,6.610051e-03) (1.426520e-01,6.526110e-03)
(1.464086e-01,6.440110e-03) (1.502641e-01,6.351550e-03) (1.542211e-01,6.260013e-03) (1.582823e-01,6.165166e-03)
(1.624505e-01,6.066752e-03) (1.667284e-01,5.964580e-03) (1.711190e-01,5.858527e-03) (1.756252e-01,5.748527e-03)
(1.802501e-01,5.634568e-03) (1.849968e-01,5.516689e-03) (1.898684e-01,5.394971e-03) (1.948684e-01,5.269536e-03)
(2.000000e-01,5.140543e-03) (2.076313e-01,4.948847e-03) (2.155538e-01,4.750844e-03) (2.237786e-01,4.547317e-03)
(2.323173e-01,4.339138e-03) (2.411817e-01,4.127253e-03) (2.503844e-01,3.912666e-03) (2.599382e-01,3.696425e-03)
(2.698566e-01,3.479606e-03) (2.801534e-01,3.263301e-03) (2.908431e-01,3.048602e-03) (3.019407e-01,2.836591e-03)
(3.134617e-01,2.628318e-03) (3.254223e-01,2.424797e-03) (3.378394e-01,2.226983e-03) (3.507302e-01,2.035767e-03)
(3.641128e-01,1.851959e-03) (3.780062e-01,1.676279e-03) (3.924296e-01,1.509348e-03) (4.074034e-01,1.351680e-03)
(4.229485e-01,1.203678e-03) (4.390868e-01,1.065626e-03) (4.558409e-01,9.376921e-04) (4.732342e-01,8.199294e-04)
(4.912912e-01,7.122767e-04) (5.100372e-01,6.145662e-04) (5.294985e-01,5.265306e-04) (5.497024e-01,4.478129e-04)
(5.706772e-01,3.779779e-04) (5.924523e-01,3.165242e-04) (6.150582e-01,2.628981e-04) (6.385268e-01,2.165071e-04)
(6.628908e-01,1.767340e-04) (6.881845e-01,1.429503e-04) (7.144433e-01,1.145288e-04) (7.417040e-01,9.085570e-05)
(7.700049e-01,7.134000e-05) (7.993857e-01,5.542270e-05) (8.298875e-01,4.258333e-05) (8.615532e-01,3.234489e-05)
(8.944272e-01,2.427705e-05) (9.285555e-01,1.799752e-05) (9.639860e-01,1.317199e-05) (1.000768e+00,9.512595e-06)
(1.038954e+00,6.775402e-06) (1.078597e+00,4.756968e-06) (1.119753e+00,3.290384e-06) (1.162479e+00,2.240976e-06)
(1.206835e+00,1.501916e-06) (1.252884e+00,9.899327e-07) (1.300690e+00,6.412702e-07) (1.350320e+00,4.080044e-07)
(1.401843e+00,2.547883e-07) (1.455333e+00,1.560543e-07) (1.510864e+00,9.367698e-08) (1.568513e+00,5.507033e-08)
(1.628362e+00,3.167995e-08) (1.690495e+00,1.781863e-08) (1.754998e+00,9.790723e-09) (1.821963e+00,5.250721e-09)
(1.891483e+00,2.745904e-09) (1.963656e+00,1.398934e-09) (2.038582e+00,6.936208e-10) (2.116368e+00,3.343573e-10)
(2.197121e+00,1.565299e-10) (2.280956e+00,7.108821e-11) (2.367989e+00,3.128307e-11) (2.458344e+00,1.332329e-11)
(2.552146e+00,5.484819e-12) (2.649527e+00,2.179718e-12) (2.750624e+00,8.351077e-13) (2.855579e+00,3.080231e-13)
(2.964538e+00,1.092180e-13) (3.077655e+00,3.717266e-14) (3.195087e+00,1.212534e-14) (3.317001e+00,3.784450e-15)
(3.443567e+00,1.128289e-15) (3.574961e+00,3.207672e-16) (3.711370e+00,8.680111e-17) (3.852983e+00,2.231571e-17)
(4.000000e+00,5.440006e-18)};
\addlegendentry{centre 0.3 (95.31\% before $0.025$)}
\addplot[green!50!black,thick] coordinates {(3.017088e-04,5.363020e-18) (3.232677e-04,1.635697e-16) (3.463670e-04,3.905161e-15) (3.711169e-04,7.414111e-14)
(3.976354e-04,1.135950e-12) (4.260487e-04,1.424045e-11) (4.564923e-04,1.479626e-10) (4.891114e-04,1.289696e-09)
(5.240612e-04,9.537622e-09) (5.615084e-04,6.047957e-08) (6.016314e-04,3.321237e-07) (6.446215e-04,1.594214e-06)
(6.906834e-04,6.747226e-06) (7.400367e-04,2.538460e-05) (7.929166e-04,8.554392e-05) (8.495751e-04,2.600612e-04)
(9.102821e-04,7.179965e-04) (9.753270e-04,1.811475e-03) (1.045020e-03,4.200786e-03) (1.119692e-03,9.002717e-03)
(1.199701e-03,1.792089e-02) (1.285427e-03,3.329184e-02) (1.377278e-03,5.797167e-02) (1.475692e-03,9.500985e-02)
(1.581139e-03,1.471111e-01) (1.694120e-03,2.159613e-01) (1.815175e-03,3.015621e-01) (1.944880e-03,4.017511e-01)
(2.083853e-03,5.120628e-01) (2.232756e-03,6.260120e-01) (2.392299e-03,7.357796e-01) (2.563243e-03,8.331786e-01)
(2.746401e-03,9.107150e-01) (2.942648e-03,9.625406e-01) (3.152917e-03,9.851328e-01) (3.378211e-03,9.776040e-01)
(3.619604e-03,9.416260e-01) (3.878245e-03,8.810291e-01) (4.155368e-03,8.011803e-01) (4.452293e-03,7.082658e-01)
(4.770435e-03,6.085939e-01) (5.111310e-03,5.080064e-01) (5.476543e-03,4.114512e-01) (5.867874e-03,3.227332e-01)
(6.287167e-03,2.444331e-01) (6.736422e-03,1.779619e-01) (7.217778e-03,1.237123e-01) (7.733530e-03,8.126586e-02)
(8.286135e-03,4.962044e-02) (8.878227e-03,2.740908e-02) (9.512628e-03,1.309221e-02) (1.019236e-02,5.111422e-03)
(1.092066e-02,2.000831e-03) (1.170101e-02,2.457090e-03) (1.253711e-02,5.373017e-03) (1.343296e-02,9.842400e-03)
(1.439282e-02,1.514497e-02) (1.542127e-02,2.072053e-02) (1.652321e-02,2.614028e-02) (1.770389e-02,3.108094e-02)
(1.896894e-02,3.530509e-02) (2.032438e-02,3.864820e-02) (2.177667e-02,4.101099e-02) (2.333274e-02,4.235470e-02)
(2.500000e-02,4.269662e-02) (2.565834e-02,4.257811e-02) (2.633403e-02,4.233188e-02) (2.702750e-02,4.196393e-02)
(2.773924e-02,4.148094e-02) (2.846972e-02,4.089016e-02) (2.921943e-02,4.019936e-02) (2.998889e-02,3.941667e-02)
(3.077861e-02,3.855056e-02) (3.158913e-02,3.760966e-02) (3.242099e-02,3.660273e-02) (3.327476e-02,3.553854e-02)
(3.415101e-02,3.442581e-02) (3.505033e-02,3.327308e-02) (3.597334e-02,3.208872e-02) (3.692065e-02,3.088077e-02)
(3.789291e-02,2.965696e-02) (3.889078e-02,2.842465e-02) (3.991492e-02,2.719074e-02) (4.096603e-02,2.596170e-02)
(4.204482e-02,2.474350e-02) (4.315202e-02,2.354165e-02) (4.428838e-02,2.236111e-02) (4.545466e-02,2.120636e-02)
(4.665165e-02,2.008136e-02) (4.788016e-02,1.898958e-02) (4.914103e-02,1.793400e-02) (5.043510e-02,1.691711e-02)
(5.176325e-02,1.594097e-02) (5.312637e-02,1.500719e-02) (5.452539e-02,1.411697e-02) (5.596125e-02,1.327111e-02)
(5.743492e-02,1.247008e-02) (5.894740e-02,1.171398e-02) (6.049970e-02,1.100262e-02) (6.209289e-02,1.033553e-02)
(6.372803e-02,9.711967e-03) (6.540623e-02,9.130982e-03) (6.712863e-02,8.591411e-03) (6.889638e-02,8.091915e-03)
(7.071068e-02,7.631007e-03) (7.257276e-02,7.207073e-03) (7.448387e-02,6.818394e-03) (7.644532e-02,6.463168e-03)
(7.845841e-02,6.139535e-03) (8.052452e-02,5.845592e-03) (8.264503e-02,5.579413e-03) (8.482139e-02,5.339065e-03)
(8.705506e-02,5.122626e-03) (8.934755e-02,4.928196e-03) (9.170040e-02,4.753910e-03) (9.411522e-02,4.597953e-03)
(9.659363e-02,4.458566e-03) (9.913731e-02,4.334055e-03) (1.017480e-01,4.222799e-03) (1.044274e-01,4.123258e-03)
(1.071773e-01,4.033974e-03) (1.099997e-01,3.953575e-03) (1.128964e-01,3.880782e-03) (1.158694e-01,3.814404e-03)
(1.189207e-01,3.753342e-03) (1.220523e-01,3.696590e-03) (1.252664e-01,3.643230e-03) (1.285652e-01,3.592432e-03)
(1.319508e-01,3.543450e-03) (1.354256e-01,3.495622e-03) (1.389918e-01,3.448363e-03) (1.426520e-01,3.401162e-03)
(1.464086e-01,3.353579e-03) (1.502641e-01,3.305240e-03) (1.542211e-01,3.255829e-03) (1.582823e-01,3.205089e-03)
(1.624505e-01,3.152816e-03) (1.667284e-01,3.098850e-03) (1.711190e-01,3.043077e-03) (1.756252e-01,2.985422e-03)
(1.802501e-01,2.925843e-03) (1.849968e-01,2.864332e-03) (1.898684e-01,2.800909e-03) (1.948684e-01,2.735619e-03)
(2.000000e-01,2.668530e-03) (2.076313e-01,2.568897e-03) (2.155538e-01,2.466040e-03) (2.237786e-01,2.360349e-03)
(2.323173e-01,2.252264e-03) (2.411817e-01,2.142269e-03) (2.503844e-01,2.030879e-03) (2.599382e-01,1.918634e-03)
(2.698566e-01,1.806093e-03) (2.801534e-01,1.693820e-03) (2.908431e-01,1.582382e-03) (3.019407e-01,1.472338e-03)
(3.134617e-01,1.364236e-03) (3.254223e-01,1.258600e-03) (3.378394e-01,1.155926e-03) (3.507302e-01,1.056677e-03)
(3.641128e-01,9.612720e-04) (3.780062e-01,8.700863e-04) (3.924296e-01,7.834417e-04) (4.074034e-01,7.016050e-04)
(4.229485e-01,6.247847e-04) (4.390868e-01,5.531290e-04) (4.558409e-01,4.867253e-04) (4.732342e-01,4.256005e-04)
(4.912912e-01,3.697231e-04) (5.100372e-01,3.190060e-04) (5.294985e-01,2.733106e-04) (5.497024e-01,2.324515e-04)
(5.706772e-01,1.962028e-04) (5.924523e-01,1.643044e-04) (6.150582e-01,1.364688e-04) (6.385268e-01,1.123886e-04)
(6.628908e-01,9.174339e-05) (6.881845e-01,7.420695e-05) (7.144433e-01,5.945383e-05) (7.417040e-01,4.716533e-05)
(7.700049e-01,3.703481e-05) (7.993857e-01,2.877210e-05) (8.298875e-01,2.210706e-05) (8.615532e-01,1.679211e-05)
(8.944272e-01,1.260388e-05) (9.285555e-01,9.343950e-06) (9.639860e-01,6.838794e-06) (1.000768e+00,4.938995e-06)
(1.038954e+00,3.517927e-06) (1.078597e+00,2.469991e-06) (1.119753e+00,1.708544e-06) (1.162479e+00,1.163677e-06)
(1.206835e+00,7.799336e-07) (1.252884e+00,5.140863e-07) (1.300690e+00,3.330360e-07) (1.350320e+00,2.119027e-07)
(1.401843e+00,1.323349e-07) (1.455333e+00,8.105800e-08) (1.510864e+00,4.866091e-08) (1.568513e+00,2.860846e-08)
(1.628362e+00,1.645861e-08) (1.690495e+00,9.258007e-09) (1.754998e+00,5.087391e-09) (1.821963e+00,2.728598e-09)
(1.891483e+00,1.427084e-09) (1.963656e+00,7.271238e-10) (2.038582e+00,3.605653e-10) (2.116368e+00,1.738311e-10)
(2.197121e+00,8.139038e-11) (2.280956e+00,3.696896e-11) (2.367989e+00,1.627114e-11) (2.458344e+00,6.930974e-12)
(2.552146e+00,2.853812e-12) (2.649527e+00,1.134358e-12) (2.750624e+00,4.346956e-13) (2.855579e+00,1.603712e-13)
(2.964538e+00,5.687821e-14) (3.077655e+00,1.936385e-14) (3.195087e+00,6.318117e-15) (3.317001e+00,1.972566e-15)
(3.443567e+00,5.882946e-16) (3.574961e+00,1.673096e-16) (3.711370e+00,4.529233e-17) (3.852983e+00,1.164907e-17)
(4.000000e+00,2.841020e-18)};
\addlegendentry{centre 0.26 (96.81\% before $0.025$)}
\draw[dashed] (axis cs:0.025,0) -- (axis cs:0.025,\pgfkeysvalueof{/pgfplots/ymax});
\addlegendimage{dashed}\addlegendentry{$t=0.025$}
\end{semilogxaxis}
\end{tikzpicture}
\caption{Baseline Fisher information per logarithmic time unit, $t\,i(t)/\mathcal I_h$, where $i(t)=\sum_j\int_0^1|\dot f_j|^2/f_j^0\,dx$ is the information per unit time and $\mathcal I_h$ the numerically integrated total, for $h=0.0125$ and the indicated bump centres. The marked cutoff is $t=0.025$.}\label{fig:joint}
\end{figure}
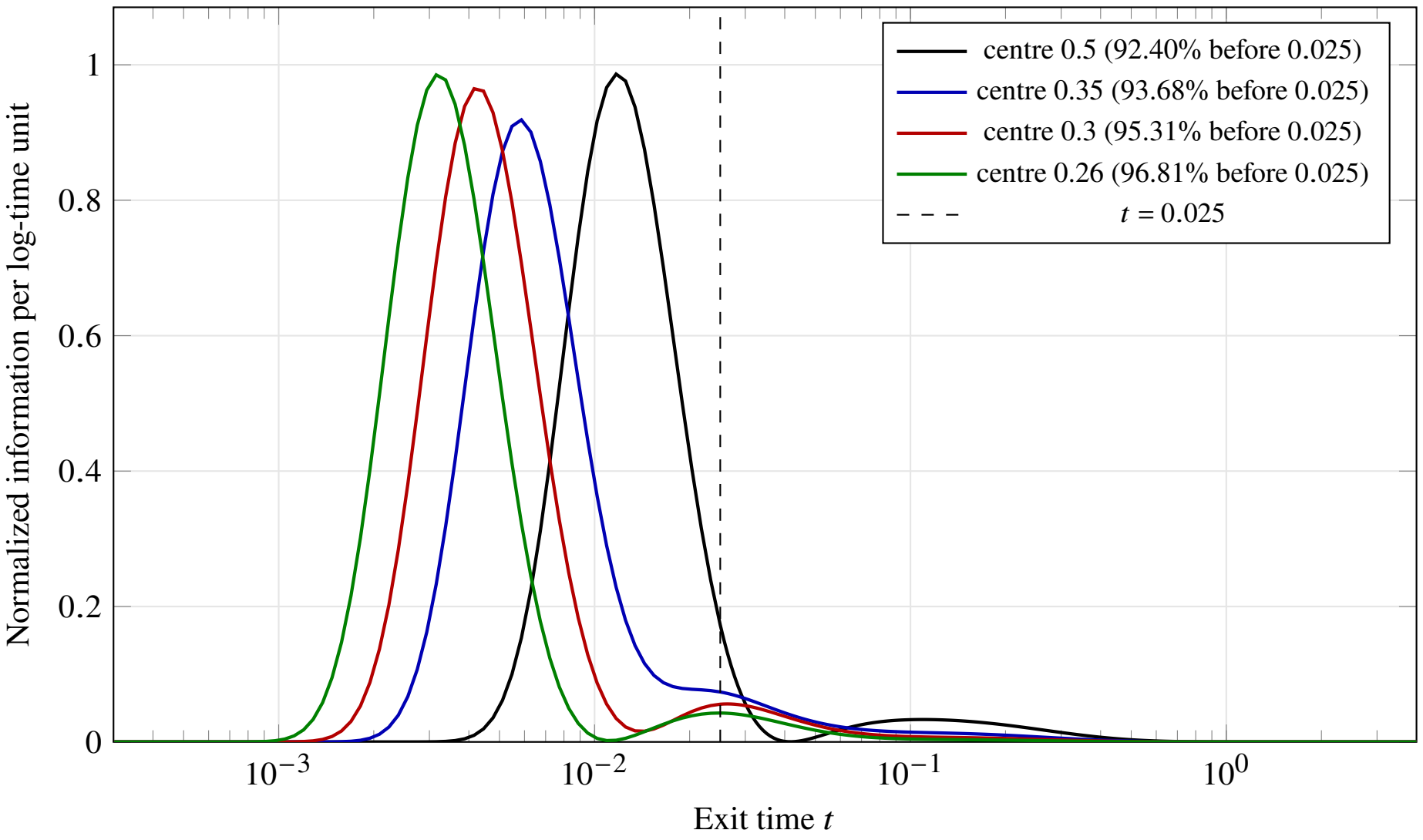

For the smooth bump $\psi(u)=\exp(4-1/[u(1-u)])$ on $(0,1)$, extended by zero, take $s=2$ and unit score amplitude $c=1$. (All derivatives vanish at the endpoints.) We computed the two channel scores by a Dirichlet resolvent image expansion at small times and pole residues at large times, independently of \eqref{cancellation}. The time integration uses $[10^{-4},4]$; the contributions of $[10^{-6},10^{-4}]$ and $[4,40]$, estimated numerically in the same way, are below $10^{-18}$ of the total for every (width, centre) pair used in the table or in Figure~\ref{fig:joint}, and the remaining tails are smaller still. At $x_0=1/2$ the local constant from \eqref{limit} is approximately $8909$; at $x_0=1/4$ it is approximately $71115$. An independent computation by Duhamel's formula in the Dirichlet eigenfunction basis reproduced both constants and the following normalized information values:
\begin{center}
\begin{tabular}{rrrr}\toprule
$h$ & Resolvent $\mathcal I_h/h^9$ & Duhamel $\mathcal I_h/h^9$ & Early fraction (resolvent)\\\midrule
0.100 & 8441 & 8439 & 90.0\%\\
0.050 & 8757 & 8756 & 91.8\%\\
0.025 & 8865 & 8867 & 92.3\%\\
0.0125 & 8897 & --- & 92.4\%\\
0.00625 & 8906 & --- & 92.4\%\\\bottomrule
\end{tabular}
\end{center}
The comparison is numerical, not an interval enclosure. The Duhamel computation at $h=0.025$ required about 800 modes; a 400-mode truncation gave an error of about 2\%. An additional independent coordinate-family check at full amplitude gave successive KL slopes $8.95,8.93,8.96,8.98$ as the width was halved from $0.2$ to $0.0125$, consistent with \eqref{KLfull}. Figure~\ref{fig:joint} shows how the information is distributed in time. With the KL weight $w(t)$, the bump $u^6(1-u)^6$, $c=0.1$ and centre $0.4$, the weighted local limit is $9.73\times10^{-4}$, and $98.7\%$ of it comes from times before the cutoff.

\section{Adaptation and approximation-aware confidence sets}
The smoothness need not be known for point estimation. For a finite range $k=2,\ldots,S$, run the appropriate estimator at each candidate $k$, and write $R_{k,j}=t_N^{k/(2k+2j+1)}$, with $j=3$ for the side-only diffusivity and $j=2$ for normalized drift or all joint-data coefficients. On the simultaneous concentration event, $\|\widehat f_k-f\|_\infty\le C R_{k,j}$ for every $k\le s$, where the true smoothness is $s$; here $C$ is a known constant, valid for the whole finite range of classes and for every estimated coefficient. Select
\[
 \widehat k=\max\{k:\|\widehat f_k-\widehat f_l\|_\infty\le2C R_{l,j}\text{ for all }l<k\}.
\]
This is Lepski's method \cite{Lepski,LMS}. Because $R_{k,j}$ decreases with $k$, candidate $s$ passes the test. The selected candidate is at least $s$ and its comparison with $s$ yields $\|\widehat f_{\widehat k}-f\|_\infty\le3C R_{s,j}$. Bounded fallbacks give the expected-risk statement. Estimate physical drift as the product of the adaptive estimates of $D$ and $g$ if using the side-only experiment. Since $\|\widehat D\widehat g-Dg\|_\infty\le\|\widehat D-D\|_\infty\|\widehat g\|_\infty+\|D\|_\infty\|\widehat g-g\|_\infty$ and the estimators are clipped to the class bounds, the product attains the slower rate of $D$. This completes Theorem~\ref{main}.

\subsection{Honesty and the obstruction to adaptation}
In the side-only experiment, honest confidence regions cannot adapt freely over full nested classes.
\begin{proposition}\label{honesty}
Let $2\le s_0<s_1$ be integers, $\alpha\in(0,1/2)$, and let $F$ denote $D$, $b$, $g$, or the pair $(D,b)$ with the sum of the sup norms. Let $C_N$ be random subsets of the corresponding coefficient space, with measurable membership events for fixed coefficients and measurable diameter (possibly infinite), such that
\[
 \inf_{(D,b)\in\mathcal P_{s_0}}\Pp_{D,b}\{F(D,b)\in C_N\}\ge1-\alpha-o(1)
\]
in the experiment $E_{\rm side}$. Put $j=3$ and $\gamma=1$ for $D$, $b$ and $(D,b)$, $j=2$ and $\gamma=2$ for $g$, and $p=2s_0+2j+1$. There are a constant baseline $F_0$, belonging to every class $\mathcal P_s$, and $c>0$ such that
\[
 \Pp_0\{\diam C_N\ge c\,t_N^{s_0/p}\}\ge1-2\alpha-o(1).
\]
In particular the expected diameter at the baseline is at least a positive constant times $t_N^{s_0/p}$, while the rate $t_N^{s_1/(2s_1+2j+1)}$ of the smoother class is of strictly smaller order.
\end{proposition}
\begin{proof}
Use the alternatives of Section~3.1 based at $(r,g)=(1,1)$, on $K_h\asymp h^{-1}$ disjoint intervals $I_m\subset[1/4,3/4]$. The constant pair $(D,b)=(1,1)$ belongs to every class because $M>2$ and $d_*<1$, and every alternative is at distance at least $c_2h^{s_0}$ from it. Write $e_{mi}=q_{mi}-q_{0i}$. For one Bernoulli observation at rate $i$ with uniform start, the cross moment of the likelihood ratios is
\[
 E_{0i}[L_{mi}L_{ni}]=1+A_{mni},\qquad A_{mni}=\int_0^1\frac{e_{mi}e_{ni}}{q_{0i}(1-q_{0i})}\dd x.
\]
Let $\ell=s_0+j$. By \eqref{local_side}, $|e_{mi}|\le Ch^\ell$ on $I_m$ and $|e_{mi}|\le Cd(x)h^{s_0+4}$ off it, and $q_{0i}(1-q_{0i})\ge c_1d(x)$, with $d(x)\ge1/4$ on $I_m$. Integrating separately on $I_m$, $I_n$ and their complement,
\[
 A_{mmi}\le C(h^{2\ell+1}+h^{2s_0+8})\le Ch^p,\qquad
 |A_{mni}|\le C(h^{\ell+s_0+5}+h^{2s_0+8})\le Ch^{p+\gamma}\quad(m\ne n).
\]
For independent observations with rate allocations $N_i$, $\sum_iN_i=N$, the cross moment is $\prod_i(1+A_{mni})^{N_i}\le\exp(\sum_iN_iA_{mni})$, valid also for negative excesses because $1+x\le e^x$. Write $P_{0,N}=\bigotimes_iP_{0i}^{\otimes N_i}$ for the baseline $N$-trial law. For the uniform mixture $\overline P$ of the alternative $N$-trial laws,
\[
 \chi^2(\overline P,P_{0,N})\le K_h^{-1}e^{CNh^p}+(1-K_h^{-1})e^{CNh^{p+\gamma}}-1.
\]
With $h=\kappa t_N^{1/p}$ and $C\kappa^p<1/p$, the first term is $O((\log N)^{1/p}N^{C\kappa^p-1/p})=o(1)$ and $Nh^{p+\gamma}=\kappa^{p+\gamma}(\log N)^{1+\gamma/p}N^{-\gamma/p}=o(1)$, so the mixture is $o(1)$ from the baseline in total variation. Under the mixture, uniform coverage gives probability at least $1-\alpha-o(1)$ that some alternative lies in $C_N$; this transfers to the baseline. At the baseline, $F_0\in C_N$ also has probability at least $1-\alpha-o(1)$. The intersection has probability at least $1-2\alpha-o(1)$ and implies $\diam C_N\ge c_2h^{s_0}$. Finally $s\mapsto s/(2s+2j+1)$ is strictly increasing.
\end{proof}
This is a diffusion-specific version of the classical confidence-band obstruction \cite{Low,HoffNickl,Bull}. No corresponding mixture obstruction for joint-data confidence regions is claimed here; a bound on the Kullback--Leibler divergence alone does not supply it.
Separation restores adaptation in either experiment, as in \cite{GineNickl2010,Bull}. Fix the experiment, a coefficient $F$ ($D$, $b$, $g$, or the pair $(D,b)$ with the norm $\norm{(D,b)}=\norm{D}+\norm{b}$; for joint coefficient regions use the pair with the slower rate) with its exponent $j$, and the finite range $2\le k\le S$. For $k<S$ write $\operatorname{dist}(F,\mathcal P_{k+1})=\inf\{\norm{F-F(D',b')}:(D',b')\in\mathcal P_{k+1}\}$, and define the separated layers $\mathcal Q_S=\mathcal P_S$ and
\[
 \mathcal Q_k=\{(D,b)\in\mathcal P_k:\operatorname{dist}(F(D,b),\mathcal P_{k+1})\ge4\rho_k\},\qquad k<S.
\]
\begin{proposition}\label{separation}
Let $\rho_2>\cdots>\rho_S>0$ be known radii such that for each $s$, uniformly over $\mathcal P_s$, with probability at least $1-\alpha$, $\norm{\widehat F_k-F}\le\rho_k$ for every $k\le s$. Put
\[
 \widehat k=\min\bigl(\{k<S:\operatorname{dist}(\widehat F_k,\mathcal P_{k+1})>2\rho_k\}\cup\{S\}\bigr),\qquad
 C_N=\{F':\norm{F'-\widehat F_{\widehat k}}\le\rho_{\widehat k}\}.
\]
Then for every $s$ and every $(D,b)\in\mathcal Q_s$, with probability at least $1-\alpha$, $\widehat k=s$, $F(D,b)\in C_N$ and $\diam C_N\le2\rho_s$. In particular $\inf_{\bigcup_s\mathcal Q_s}\Pp\{F\in C_N\}\ge1-\alpha$, and the diameter is bounded above at the rate of the true layer.
\end{proposition}
\begin{proof}
The classes are nested, $\mathcal P_s\subset\mathcal P_{k+1}$ for $k<s$, and $\operatorname{dist}(\cdot,\mathcal P_{k+1})$ is $1$-Lipschitz. On the event, for $k<s$ we have $\operatorname{dist}(\widehat F_k,\mathcal P_{k+1})\le\norm{\widehat F_k-F}\le\rho_k$, so the condition defining $\widehat k$ fails for every $k<s$. If $s<S$, then $\operatorname{dist}(\widehat F_s,\mathcal P_{s+1})\ge4\rho_s-\rho_s>2\rho_s$, so it holds at $k=s$. Hence $\widehat k=s$, and the triangle inequality gives coverage and the diameter.
\end{proof}
The concentration proofs of Sections 3 and 4, with $t_N$ replaced by $\log(N/\alpha)/N$, supply the event with $\rho_k=C(\log(N/\alpha)/N)^{k/(2k+2j+1)}$ and the known constant $C$ of the adaptation rule; these radii are decreasing in $k$ when $\log(N/\alpha)/N<1$. The statement is per chosen coefficient metric; separation in the $D,b$ metric is not asserted to imply separate optimal-width adaptation for $g$.

\subsection{Finite-grid and sieve guarantees}\label{sec:grid}
For fixed smoothness, the concentration proofs of Sections 3 and 4 give simultaneous bands by replacing $t_N$ with $\log(N/\alpha)/N$.
\begin{proposition}\label{randomgrid}
Fix $s$ and the experiment, and suppose that, uniformly over $\mathcal P_s$, $\Pp(\norm{\widehat F-F}\le R_F\text{ for every chosen coefficient }F\in\{D,b,g\})\ge1-\alpha$, with radii $R_F=C(\log(N/\alpha)/N)^{s/(2s+2j+1)}$, where $j=j(F)$ is the exponent of the coefficient $F$ in the chosen experiment. Let $\mathcal A_K$ be deterministic sieves of continuous pairs with certified sup-norm approximation budgets $\epsilon_{D,K},\epsilon_{b,K}$ for every pair of the class, and let $\mathcal T_K$ be the set of pairs within these budgets of some member of $\mathcal A_K$. On the band event, the true pair belongs to the intersection of the bands with $\mathcal P_s\cap\mathcal T_K$ for every $K$, hence also for any measurable data-selected order $K$. Each projected coefficient diameter is at most $2R_F$.
\end{proposition}
The bands are coefficient bands, so the diameter bound is immediate; the content of the proposition is the coverage after intersecting the bands with the approximation tubes, uniformly in $K$.
\begin{proof}
The approximation budgets put the true pair in every $\mathcal T_K$, the band event puts it in every band, and the triangle inequality bounds the diameters. Under the stated model and approximation assumptions, the resulting region is nonempty with probability at least $1-\alpha$.
\end{proof}
Computing the feasible set efficiently is a separate problem. For replicated fixed sites in the side-only experiment there is a direct forward-bias version. Let $x_l$ be a mesh of covering radius $\eta$, with $n_{li}\ge1$ independent Bernoulli trials at each of the $m_0$ settings $(x_l,\lambda_i)$, and put $T_{li}=\sqrt{\log(2m_0/\alpha)/(2n_{li})}$, $T=\max T_{li}$. For a candidate $(D^a,b^a)\in\mathcal A_K$ let $u^a_{j,i}$ and $q^a_i$ be its exact channels and profiles, $k=1+M'/d_*$,
\[
 E_{j,i,K}(a)=\min\{\lambda_i^{-1},e^k/(d_*k)\}\bigl(\epsilon_{D,K}\norm{(u^a_{j,i})''}+\epsilon_{b,K}\norm{(u^a_{j,i})'}\bigr),\qquad
 B_{i,K}(a)=f_i^{-1}\max_jE_{j,i,K}(a),
\]
with $f_i>0$ a known uniform lower bound on $F_i$ for admissible pairs, that is, continuous pairs with $D\ge d_*$ and $\norm{D}+\norm{b}\le M'$, for a fixed $M'>M$; they include $\mathcal P_s$ and the sieve members. Each sieve $\mathcal A_K$ is finite. Its members are admissible but need not belong to $\mathcal P_s$, so their channels are defined. The norms of $(u^a_{j,i})'$ and $(u^a_{j,i})''$ in $E_{j,i,K}(a)$ are replaced by certified upper bounds. Call a candidate feasible if $|\widehat q_{li}-q^a_i(x_l)|\le T_{li}+B_{i,K}(a)$ at every setting.
\begin{proposition}\label{fixedgrid}
On a single event of probability at least $1-\alpha$, the true pair lies, for every $K$ (including measurable data-selected orders), in the union of the approximation tubes of the feasible candidates intersected with $\mathcal P_s$. If $B_K$ bounds $B_{i,K}(a)$ over the feasible candidates and the known constant $L_q$ bounds the Lipschitz constants of the admissible profiles, this region has diameter at most $C(2T+4B_K+2L_q\eta)^{s/(s+3)}$ in $(D,b)$ and $C(2T+4B_K+2L_q\eta)^{s/(s+2)}$ in $g$.
\end{proposition}
\begin{proof}
For a pair $(D,b)$ within the budgets of a candidate, the channel difference satisfies the zero-Dirichlet equation with operator $\lambda_i-\mathcal L$ and the coefficient-mismatch forcing, so the resolvent maximum principle gives
\begin{equation}\label{sieve}
 e_{j,i}=\norm{u_{j,i}-u_{j,i}^a}\le
 \frac{\epsilon_{D,K}\norm{(u_{j,i}^a)''}+\epsilon_{b,K}\norm{(u_{j,i}^a)'}}{\lambda_i}.
\end{equation}
The factor $1/\lambda_i$ can be improved for small rates: with $H(x)=e^k(1-e^{-kx})/(d_* k)$, $H\ge0$ at the boundary and $-\mathcal LH=e^{k(1-x)}(Dk-b)/d_*\ge1$, so the killed mean exit time is at most $e^k/(d_*k)$, and positivity of the killed resolvent gives
\[
 \|(\lambda-\mathcal L)^{-1}\|_{\infty\to\infty}\le\min\{\lambda^{-1},e^k/(d_*k)\}.
\]
Hence $e_{j,i}\le E_{j,i,K}(a)$. The exact identity
\[
 q_i-q_i^a=\frac{(u_{0,i}-u_{0,i}^a)(1-q_i^a)-(u_{1,i}-u_{1,i}^a)q_i^a}{F_i}
\]
and $0\le q_i^a\le1$ give $|q_i-q_i^a|\le\max(e_{0,i},e_{1,i})/F_i\le B_{i,K}(a)$. Hoeffding's inequality and a union bound give the event $|\widehat q_{li}-q_i(x_l)|\le T_{li}$ at all settings, with probability at least $1-\alpha$; on it every candidate approximating the truth within the budgets is feasible, for every $K$. Any admissible member of a feasible tube is within $T_{li}+2B_{i,K}(a)$ of $\widehat q_{li}$ on the mesh, so two members differ there by at most $2T+4B_K$ and, by the Lipschitz bound, by at most $2T+4B_K+2L_q\eta$ in sup norm. Theorem~\ref{det} gives the diameters. A finite sieve with such budgets is obtained by piecewise linear interpolation on $K$ equal subintervals with the nodal values rounded to a grid of mesh $\delta_K$, upward for $D$: the interpolation error and the quantization give $\epsilon_{D,K}\le\norm{D''}/(8K^2)+\delta_K\le M/(8K^2)+\delta_K$, a known uniform budget for each coefficient, and likewise $\epsilon_{b,K}\le M/(8K^2)+\delta_K$; the rounded interpolants are admissible once $2\delta_K\le M'-M$.
\end{proof}
With a numerical ODE solver the radii must be enlarged by certified numerical errors. Replicated-site Hoeffding bands are not assumed for the random-start experiment.

\section{Discussion and reproducibility}
The rate comparison in Theorem~\ref{main} distinguishes the normalized drift from the physical drift: with unknown diffusivity the latter is limited by diffusivity recovery in the side-only experiment. In the joint experiment the two-moment inverse removes this discrepancy. The full-likelihood lower bound proves that these two moments suffice for optimal orders, not that they form sufficient statistics in the likelihood sense. 

The proofs use fixed rates and observed uniform starts. Unknown smoothness in a finite integer range is handled by comparison of estimators. Honest adaptation without separation is obstructed for side-only data. The full joint-data analogue of the sharp confidence-width obstruction, timing measurement error and efficient certified computation of sieve regions remain open in this treatment.

\paragraph{Reproducibility.} The programs for the computations reported here (the resolvent and Duhamel computations of the local information, the image-series bounds of Lemma~\ref{densitylemma}, the coordinate-family divergences, the simulations of Section~3 and independent exact checks of selected algebra and exponents) are archived at Zenodo, \href{https://doi.org/10.5281/zenodo.25377768}{doi:10.5281/zenodo.25377768}. These programs produce every number, table and figure reported in the paper. Finite numerical agreement is not a proof of the continuum estimates. The exact identities used in the proofs, namely \eqref{wron}, \eqref{schw}, \eqref{driftbvp}, \eqref{knownD}, the integral identity of Section~2.1, \eqref{momentinverse}, \eqref{cancellation}, \eqref{coord}, the quotient identity and bound and the escape-time supersolution of Section~\ref{sec:grid}, are verified in Lean~4 with Mathlib, as are the proof of Theorem~\ref{det} step by step (including the finite-interval derivative interpolation), the rate arithmetic of Sections~3 and~5, the adaptation rule and Proposition~\ref{separation}, the divergence chain of Section~5.3, the one-trial divergence of Section~3.1 and the steps of Proposition~\ref{honesty}. The classical and analytic inputs enter these verifications as explicit hypotheses: Lemmas~\ref{densitylemma} and~\ref{weightlemma}, the kernel bounds \eqref{local_side}, Fano's inequality, the concentration inequalities and the passage from $\chi^2$ to total variation; these estimates are not formalized.

\begin{appendix}
\section{Details of the proof of Lemma~\ref{densitylemma}}\label{app:density}
Fix a compact strip $J\Subset(0,1)$, $1/2\le r\le2$, $\|r\|_{C^2}\le M_2$, with $r$ smooth and equal to one near both endpoints. All constants in this section may depend on $M_2,J$ but not on higher derivatives of $r$ or the width of the neighborhood on which $r=1$. Denote the exit density by $f=f_j$, the killed semigroup by $P_t$, and $w(t)=1+t+t^{-1}$.

\paragraph{Intrinsic and gauge comparisons.} Set $y(x)=\int_0^x\sqrt{r(u)}\dd u$, $L=y(1)\in[2^{-1/2},2^{1/2}]$. The transformed operator is $\partial_y^2+\beta\partial_y$, with $\beta=r'/(2r^{3/2})$. With $B_y=\beta$, $B(0)=0$, direct differentiation gives
\[
 B(y(x))=\tfrac12\log\frac{r(x)}{r(0)},\quad
 Q=\tfrac12\beta_y+\tfrac14\beta^2=\frac{r''}{4r^2}-\frac{5(r')^2}{16r^3}.
\]
In particular $\norm{B}\le\log 2$ and $\norm{Q}\le M_2+(5/2)M_2^2=:Q_*$. For Brownian motion of generator $\partial_y^2$, the stopped drift change of measure at time $t$ is
\[
 \exp\left\{\frac{B(Y_t)-B(Y_0)}2-\int_0^tQ(Y_u)\dd u\right\}.
\]
This follows from It\^o's formula and the exponential martingale \cite[Section~3.5]{KaratzasShreve}, which is valid on every bounded time interval because $\beta$ is bounded. Apply it on the event of exit through endpoint $jL$ in a time interval and then pass to densities by continuity. The same calculation on surviving paths gives a killed-kernel comparison. With $f^0_{j,L}$ and $k_L$ the Brownian exit density and killed kernel on $(0,L)$,
\begin{align*}
 \tfrac12 e^{-Q_*t}f^0_{j,L}(t,y(x))&\le f_j(t,x)\le2e^{Q_*t}f^0_{j,L}(t,y(x)),\\
 \tfrac12 e^{-Q_*t} k_L(t,y(x),y(z))\sqrt{r(z)}&\le p_t(x,z)\\
 &\le2e^{Q_*t} k_L(t,y(x),y(z))\sqrt{r(z)}.
\end{align*}
Here $p_t$ is with respect to Lebesgue measure; for the speed measure $r(z)\dd z$ divide by $r(z)$, which does not affect comparability. This also establishes the uniform dependence on $L$.

\paragraph{Small times.} This completes the image-series calculation behind \eqref{smallt}. Writing $d=y/L$, $\tau=t/L^2$, and $G(z)=ze^{-z^2/(4\tau)}$, set $S=\sum_{n\in\mathbb Z}G(d+2n)$. Pair the images at $\pm2n$ if $d\le1/2$. The mean-value bound is
\[
 |S/G(d)-1|\le 2\sum_{n\ge1}\left(1+\frac{(2n+1/2)^2}{2\tau}\right)e^{-n(2n-1)/(2\tau)}.
\]
For $\tau\le1/64$, each summand is maximal at $1/\tau=64$ (differentiate with respect to $1/\tau$), and $2[1+32(2n+1/2)^2]\le402n^2$. Using $e>2$, $n(2n-1)\ge n$ and $n^2\le4^{n-1}$ gives the bound $402\,2^{-32}/(1-4\,2^{-32})<9.36\times10^{-8}$. For $d>1/2$ write $P_n=G(d+2n)-G(2n+2-d)$. On $z\in[d,2-d]$, $-G'(z)>0$ and
\[
 \frac{-G'(z+2n)}{-G'(z)}\le2(1+4n)^2e^{-n(n+1/2)/\tau}.
\]
Integrate over the same interval for numerator and denominator. For $n\ge1$, $(1+4n)^2\le25\,4^{n-1}$ and $n(n+1/2)\ge3n/2$, so the sum of ratios is at most $50\,2^{-96}/(1-4\,2^{-96})<6.32\times10^{-28}$. Finally $-G'(d+u)/G(d)\asymp \tau^{-1}e^{-c u/\tau}$ in the sense of upper and lower bounds with possibly different positive $c$, since $1\le 2d+u\le2$ and $d\ge1/2$. Integrating $0\le u\le2(1-d)$ yields $P_0\asymp G(d)\min(1,(1-d)/\tau)$. Reflection treats the other endpoint. Rescaling gives \eqref{smallt}, with constants uniform on the compact range of lengths. In particular on any slightly enlarged compact interior strip,
\[
 f_j(t,x)\le C t^{-3/2}e^{-c_J/t} \qquad(0<t\le t_0),
\]
where $t_0>0$ is fixed sufficiently small.

\paragraph{Schauder chain.} Choose $\varepsilon>0$ and $t_0\le1$ so the cylinders of radius $\rho=\varepsilon t$ around $(t,x)$, $x\in J$, stay inside a larger compact strip and positive times. On the unit cylinder put $F(\sigma,\xi)=f(t+\rho^2\sigma,x+\rho\xi)$. Then
\[
 F_\sigma=A_\rho F_{\xi\xi},\quad A_\rho=r(x+\rho\xi)^{-1},\quad 1/2\le A_\rho\le2,
\]
\[
 [A_\rho]_{C^\alpha}\le2^{1-\alpha}\rho\norm{(1/r)'}\le2^{3-\alpha}\rho M_2,
 \qquad 0<\alpha<1.
\]
Since the coefficient is time-independent, this is also a parabolic H\"older bound. The interior nondivergence Schauder estimate \cite[Theorem~4.9]{Lieberman}, with zero lower-order coefficients and zero source, on two fixed nested smaller cylinders, first bounds $F_\xi,F_\sigma$ by $C\sup|F|$; apply it again to $F_\sigma$, which solves the identical homogeneous equation. This bounds $(F_\sigma)_\xi$ and $(F_\sigma)_\sigma$ at the center by the same quantity. Smoothness for each fixed coefficient justifies differentiation; the constants require only ellipticity and the displayed H\"older bound. Equivalently use time differences on nested cylinders before taking their limit.

On the original cylinder the intrinsic distance changes by $O(t)$ and time by $O(t^2)$. Thus $|D_j(x')^2/(4t')-D_j(x)^2/(4t)|\le C$; algebraic prefactors in \eqref{smallt} and the bounded-time gauge factors are uniformly comparable. It follows that $\sup|F|\le Cf(t,x)$. Returning to physical coordinates yields
\[
 |f_x|\le Ct^{-1}f,\quad |f_t|\le Ct^{-2}f,\quad
 |f_{tx}|\le Ct^{-3}f,\quad |f_{tt}|\le Ct^{-4}f.
\]
The weighted squared derivative sum divided by $f$ is bounded by $Ct^{-21/2}e^{-c_J/t}$; this is integrable at zero. In particular the unweighted supremum norms of the indicated derivatives on $J$ have integrable small-time envelopes.

\paragraph{Positive times and tail.} For any $0<a<b<\infty$, the killed Brownian kernel on the unit interval satisfies $k_1(v,u,z)\asymp d(u)d(z)$ uniformly for $v\in[a,b]$, where $d(u)=\min(u,1-u)$. One explicit proof uses the sine expansion: $|\sin(n\pi u)|\le n\sin(\pi u)$ gives the upper bound. For the lower bound split the time in half, restrict the intermediate integral to $[1/3,2/3]$, and use strict positivity and the parabolic boundary point lemma for each half-kernel. The ratio of each half-kernel to $d(u)$ extends continuously and positively to both boundaries, uniformly on the compact time and intermediate-position ranges, by the sine series and the boundary point lemma. Rescaling $k_L(v,y,z)=L^{-1}k_1(v/L^2,y/L,z/L)$ and the gauge comparison therefore give $p_v(x,z)\asymp d(x)d(z)$ uniformly over the coefficient class on any fixed compact positive-time interval. No estimate uniform as $v\to\infty$ is needed.

For $t\ge t_0$, take a fixed cylinder with time radius at most $t_0/4$ and let $u=t-t_0/2$. Then $f(t',x')=P_{t'-u}f(u)(x')$ and $t'-u\in[t_0/4,3t_0/4]$. The kernel comparison gives $\sup|F|\le Cf(t,x)$ on the strip by comparing the common integral $\int d(z)f(u,z)\dd z$. The Schauder chain at this fixed radius gives all four derivative bounds with $C$ in place of the powers of $t$. The mean exit time satisfies $m''=-r$, and comparison with $x(1-x)$ yields $\sup m\le1/4$. Thus $P_x(T>1/2)\le1/2$ and the strong Markov property gives $\norm{P_v1}\le 2e^{-(2\log2)v}$. At $t_0/2$, the Brownian formula and gauge comparison bound $\norm{f(t_0/2)}$ uniformly. The semigroup consequently bounds $f(t,x)\le Ce^{-\gamma t}$ for $t\ge t_0$ and some uniform $\gamma>0$. Hence $w(t)$ times each squared derivative divided by $f$ is bounded by $C(1+t)e^{-\gamma t}$ for $t\ge t_0$ (absorbing $t_0^{-1}$ in $C$). This proves \eqref{derivativeintegral}.

\paragraph{Log ratios.} The two endpoint distances under the intrinsic map are uniformly comparable to the original ones. In \eqref{smallt}, the algebraic factors have bounded ratios and the squared-distance exponents differ by at most $C/t$. The elementary inequality $\min(1,Az)/\min(1,z)\in[\min(1,A),\max(1,A)]$ handles the second boundary factor. For sufficiently large $t$, the first sine term in the Brownian exit-density expansion dominates uniformly because $\sum_{n\ge2}n^2 e^{-(n^2-1)\pi^2t/L^2}\to0$ uniformly in $L$. On compact positive times, positivity and simple boundary zeros give the corresponding comparison to $\sin(\pi y/L)$, by the same boundary argument as above. The large-time exponential rate difference is $O(t)$, the sine ratio is bounded, and the gauge adds at most $\log2+Q_*t$. The same distance argument applies to the bi-Lipschitz map $\phi$ in the baseline coordinate family. This establishes \eqref{log} globally in $x$, including boundary approaches.
\end{appendix}

\begin{acks}[Acknowledgments]
J.~A. Vega Coso is the corresponding author.

\textbf{Statement on AI use.} Both authors used AI tools in this work: T.~Newton used OpenAI ChatGPT and J.~A. Vega Coso used Claude (Anthropic). The tools aided exploration, symbolic, numerical and formal verification, and the preparation of the text. The research direction and the mathematical content remain the authors' responsibility. The theorems were accepted only on the basis of proofs; the numerical computations are reported as such and are not claimed as theorems.
\end{acks}

\begin{supplement}
\stitle{Programs and formal verification}
\sdescription{This supplement contains the programs for the computations reported in the paper (resolvent and Duhamel computations of the local information, image-series bounds, coordinate-family divergences, simulations and exact checks of selected algebra), archived at Zenodo, doi:10.5281/zenodo.25377768.}
\end{supplement}


\begin{thebibliography}{99}
\bibitem{Abundo} M. Abundo, Inverse first-passage problems of a diffusion with resetting, \emph{Theory Probab. Math. Statist.} \textbf{112} (2025), 17--36. \href{https://doi.org/10.1090/tpms/1225}{doi:10.1090/tpms/1225}.
\bibitem{BalChou} G. Bal and T. Chou, On the reconstruction of diffusions from first-exit time distributions, \emph{Inverse Problems} \textbf{20} (2004), 1053--1065. \href{https://doi.org/10.1088/0266-5611/20/4/004}{doi:10.1088/0266-5611/20/4/004}.
\bibitem{BHR} R. Belousov, A. Hassanali and E. Rold\'an, Statistical physics of inhomogeneous transport: Unification of diffusion laws and inference from first-passage statistics, \emph{Phys. Rev. E} \textbf{106} (2022), 014103. \href{https://doi.org/10.1103/PhysRevE.106.014103}{doi:10.1103/PhysRevE.106.014103}.
\bibitem{Besga} B. Besga, A. Bovon, A. Petrosyan, S. N. Majumdar and S. Ciliberto, Optimal mean first-passage time for a Brownian searcher subjected to resetting: experimental and theoretical results, \emph{Phys. Rev. Research} \textbf{2} (2020), 032029. \href{https://doi.org/10.1103/PhysRevResearch.2.032029}{doi:10.1103/PhysRevResearch.2.032029}.
\bibitem{BorodinSalminen} A. N. Borodin and P. Salminen, \emph{Handbook of Brownian Motion---Facts and Formulae}, 2nd ed., Birkh\"auser, Basel, 2002. \href{https://doi.org/10.1007/978-3-0348-8163-0}{doi:10.1007/978-3-0348-8163-0}.
\bibitem{Bull} A. D. Bull, Honest adaptive confidence bands and self-similar functions, \emph{Electron. J. Stat.} \textbf{6} (2012), 1490--1516. \href{https://doi.org/10.1214/12-EJS720}{doi:10.1214/12-EJS720}.
\bibitem{CGR} F. Comte, V. Genon-Catalot and Y. Rozenholc, Penalized nonparametric mean square estimation of the coefficients of diffusion processes, \emph{Bernoulli} \textbf{13} (2007), 514--543. \href{https://doi.org/10.3150/07-BEJ5173}{doi:10.3150/07-BEJ5173}.
\bibitem{Dalalyan} A. Dalalyan, Sharp adaptive estimation of the drift function for ergodic diffusions, \emph{Ann. Statist.} \textbf{33} (2005), 2507--2528. \href{https://doi.org/10.1214/009053605000000615}{doi:10.1214/009053605000000615}.
\bibitem{EllaMintsa} E. M. Ella-Mintsa, Minimax rates of convergence for the nonparametric estimation of the diffusion coefficient from time-homogeneous SDE paths, \href{https://arxiv.org/abs/2501.15933}{arXiv:2501.15933} (2025). \href{https://doi.org/10.48550/arXiv.2501.15933}{doi:10.48550/arXiv.2501.15933}.
\bibitem{EvansMajumdar} M. R. Evans and S. N. Majumdar, Diffusion with stochastic resetting, \emph{Phys. Rev. Lett.} \textbf{106} (2011), 160601. \href{https://doi.org/10.1103/PhysRevLett.106.160601}{doi:10.1103/PhysRevLett.106.160601}.
\bibitem{EMS} M. R. Evans, S. N. Majumdar and G. Schehr, Stochastic resetting and applications, \emph{J. Phys. A: Math. Theor.} \textbf{53} (2020), 193001. \href{https://doi.org/10.1088/1751-8121/ab7cfe}{doi:10.1088/1751-8121/ab7cfe}.
\bibitem{GineNickl2010} E. Gin\'e and R. Nickl, Confidence bands in density estimation, \emph{Ann. Statist.} \textbf{38} (2010), 1122--1170. \href{https://doi.org/10.1214/09-AOS738}{doi:10.1214/09-AOS738}.
\bibitem{GineNickl} E. Gin\'e and R. Nickl, \emph{Mathematical Foundations of Infinite-Dimensional Statistical Models}, Cambridge University Press, 2016. \href{https://doi.org/10.1017/CBO9781107337862}{doi:10.1017/CBO9781107337862}.
\bibitem{GHR} E. Gobet, M. Hoffmann and M. Rei\ss, Nonparametric estimation of scalar diffusions based on low frequency data, \emph{Ann. Statist.} \textbf{32} (2004), 2223--2253. \href{https://doi.org/10.1214/009053604000000797}{doi:10.1214/009053604000000797}.
\bibitem{Hoffmann} M. Hoffmann, Adaptive estimation in diffusion processes, \emph{Stochastic Process. Appl.} \textbf{79} (1999), 135--163. \href{https://doi.org/10.1016/S0304-4149(98)00074-X}{doi:10.1016/S0304-4149(98)00074-X}.
\bibitem{HoffNickl} M. Hoffmann and R. Nickl, On adaptive inference and confidence bands, \emph{Ann. Statist.} \textbf{39} (2011), 2383--2409. \href{https://doi.org/10.1214/11-AOS903}{doi:10.1214/11-AOS903}.
\bibitem{KaratzasShreve} I. Karatzas and S. E. Shreve, \emph{Brownian Motion and Stochastic Calculus}, 2nd ed., Springer, 1991. \href{https://doi.org/10.1007/978-1-4612-0949-2}{doi:10.1007/978-1-4612-0949-2}.
\bibitem{Lepski} O. V. Lepski\u{\i}, On a problem of adaptive estimation in Gaussian white noise, \emph{Theory Probab. Appl.} \textbf{35} (1990), 454--466. \href{https://doi.org/10.1137/1135065}{doi:10.1137/1135065}.
\bibitem{LMS} O. V. Lepski, E. Mammen and V. G. Spokoiny, Optimal spatial adaptation to inhomogeneous smoothness: an approach based on kernel estimates with variable bandwidth selectors, \emph{Ann. Statist.} \textbf{25} (1997), 929--947. \href{https://doi.org/10.1214/aos/1069362731}{doi:10.1214/aos/1069362731}.
\bibitem{Lieberman} G. M. Lieberman, \emph{Second Order Parabolic Differential Equations}, World Scientific, 1996. \href{https://doi.org/10.1142/3302}{doi:10.1142/3302}.
\bibitem{Low} M. G. Low, On nonparametric confidence intervals, \emph{Ann. Statist.} \textbf{25} (1997), 2547--2554. \href{https://doi.org/10.1214/aos/1030741084}{doi:10.1214/aos/1030741084}.
\bibitem{B1} T. Newton and J. A. Vega Coso, Exit-pair rigidity, neutral restart laws, and inverse reconstruction in one dimension, \href{https://arxiv.org/abs/2611.27853}{arXiv:2611.27853} (2026). \href{https://doi.org/10.48550/arXiv.2611.27853}{doi:10.48550/arXiv.2611.27853}.
\bibitem{Nickl} R. Nickl, \emph{Bayesian Non-linear Statistical Inverse Problems}, Zurich Lectures in Advanced Mathematics, EMS Press, Berlin, 2023. \href{https://doi.org/10.4171/ZLAM/30}{doi:10.4171/ZLAM/30}.
\bibitem{NicklSohl} R. Nickl and J. S\"ohl, Nonparametric Bayesian posterior contraction rates for discretely observed scalar diffusions, \emph{Ann. Statist.} \textbf{45} (2017), 1664--1693. \href{https://doi.org/10.1214/16-AOS1504}{doi:10.1214/16-AOS1504}.
\bibitem{PalPrasad} A. Pal and V. V. Prasad, First passage under stochastic resetting in an interval, \emph{Phys. Rev. E} \textbf{99} (2019), 032123. \href{https://doi.org/10.1103/PhysRevE.99.032123}{doi:10.1103/PhysRevE.99.032123}.
\bibitem{ProtterWeinberger} M. H. Protter and H. F. Weinberger, \emph{Maximum Principles in Differential Equations}, Springer, 1984. \href{https://doi.org/10.1007/978-1-4612-5282-5}{doi:10.1007/978-1-4612-5282-5}.
\bibitem{Redner} S. Redner, \emph{A Guide to First-Passage Processes}, Cambridge University Press, 2001. \href{https://doi.org/10.1017/CBO9780511606014}{doi:10.1017/CBO9780511606014}.
\bibitem{Sezik} E. Sezik, J. Knight, H. Alston, C. Roberts, T. Bertrand, G. Pruessner and L. Cocconi, Conditional splitting probabilities for hidden-state inference in drift-diffusive processes, \emph{Proc. R. Soc. A} \textbf{482} (2026), 20250716. \href{https://doi.org/10.1098/rspa.2025.0716}{doi:10.1098/rspa.2025.0716}.
\bibitem{Stone} C. J. Stone, Optimal global rates of convergence for nonparametric regression, \emph{Ann. Statist.} \textbf{10} (1982), 1040--1053. \href{https://doi.org/10.1214/aos/1176345969}{doi:10.1214/aos/1176345969}.
\bibitem{TalFriedman} O. Tal-Friedman, A. Pal, A. Sekhon, S. Reuveni and Y. Roichman, Experimental realization of diffusion with stochastic resetting, \emph{J. Phys. Chem. Lett.} \textbf{11} (2020), 7350--7355. \href{https://doi.org/10.1021/acs.jpclett.0c02122}{doi:10.1021/acs.jpclett.0c02122}.
\bibitem{Tsybakov} A. B. Tsybakov, \emph{Introduction to Nonparametric Estimation}, Springer, 2009. \href{https://doi.org/10.1007/b13794}{doi:10.1007/b13794}.
\bibitem{Villarroel} J. Villarroel, The double barrier problem for Brownian motion with Poissonian resetting, \emph{J. Phys. A: Math. Theor.} \textbf{55} (2022), 384003. \href{https://doi.org/10.1088/1751-8121/ac864a}{doi:10.1088/1751-8121/ac864a}.
\bibitem{WongShen} W. H. Wong and X. Shen, Probability inequalities for likelihood ratios and convergence rates of sieve MLEs, \emph{Ann. Statist.} \textbf{23} (1995), 339--362. \href{https://doi.org/10.1214/aos/1176324524}{doi:10.1214/aos/1176324524}.
\end{thebibliography}
\end{document}